\documentclass[12pt, reqno]{amsart}
\usepackage{graphicx} 
\usepackage{tikz}
\usetikzlibrary{arrows.meta,positioning,fit,backgrounds}
\usepackage{amsmath, amsthm, amscd, amsfonts, amssymb, graphicx, color, mathtools, ytableau}
\usepackage[bookmarksnumbered, colorlinks, plainpages]{hyperref}
\usepackage{cleveref}
\usepackage{pgffor}
\usepackage{booktabs}
\usepackage{listings}
\usepackage{enumitem}
\usepackage{textcomp}
\lstdefinestyle{maplecode}{basicstyle=\small\ttfamily,upquote=true,breaklines=true}

\newtheorem{theorem}{Theorem}[section]
\newtheorem{lemma}[theorem]{Lemma}
\newtheorem{proposition}[theorem]{Proposition}
\newtheorem{corollary}[theorem]{Corollary}
\theoremstyle{definition}
\newtheorem{definition}[theorem]{Definition}
\newtheorem{example}[theorem]{Example}

\newtheorem{conjecture}[theorem]{Conjecture}

\theoremstyle{remark}
\newtheorem{remark}[theorem]{Remark}
\numberwithin{equation}{section}

\newcommand{\lis}{\mathrm{lis}}

\newcommand{\vanish}[1]{}

\title{2-Colored Noncrossing Set Partitions and 1234-Avoiding Permutations}

\author{Seongjune Han}
\author{Anna Pun}  
\author{Catherine Yan}
\author{Chenchen Zhao} 

\address[Han]{Department of Mathematics, Texas A\&M University, College Station, TX 77843}
\email{shan@tamu.edu}  

\address[Pun]{Department of Mathematics, CUNY Baruch College, New York, NY 10010} 
\email{anna.pun@baruch.cuny.edu} 

\address[Yan]{Department of Mathematics, Texas A\&M University, College Station, TX 77843}
\email{huafei-yan@tamu.edu}  

\address[Zhao]{Department of Mathematics, University of  California, Davis, CA 95616 } 
\email{cczhao@ucdavis.edu}

\begin{document}

\begin{abstract}
    We prove that $1234$-avoiding permutations of length $n+3$ containing $123$ as a subsequence are equinumerous with $2$-colored noncrossing set partitions of  $[n+1]$  by showing that both classes are enumerated by the binomial transform of the Baxter numbers. We provide two proofs of this result, one bijective and one analytic. We also present several combinatorial extensions and enumerative results for related sequences.
\end{abstract}
\maketitle

\section{Introduction}

Let $S_n$ be the set of permutations of length $n$. 
Given $\pi=\pi_1 \pi_2 \cdots \pi_n \in S_n$, 
a subsequence $\pi_{i_1} \pi_{i_2}\cdots \pi_{i_k}$  is called an \emph{increasing subsequence} of $\pi$ if 
\[
i_1 < \cdots < i_k \qquad \text{and} \qquad \pi_{i_1} < \cdots < \pi_{i_k}.
\]
An increasing subsequence of $\pi$ is called 
 a \emph{longest increasing subsequence} (LIS) if it  has maximum length among all increasing subsequences of $\pi$. 
For integers $k, n \in \mathbb{N}$ and $k \geq 1$, define the subset $\mathcal{L}_{n}(k) \subset {S}_{n+k}$ by letting 
\[
\mathcal{L}_{n}(k) :=\{ \pi \in {S}_{n+k} : 12\cdots k \text{ is an LIS of $\pi$}\}. 
\]
In other words, $\mathcal{L}_n(k)$ consists of all  $12\cdots (k+1)$-avoiding permutations in ${S}_{n+k}$ that contain $12\cdots k$ as a subsequence. 
This set arose naturally in a collaborative research project involving 
 the last three authors  on the correspondence between integer sequences and vacillating tableaux \cite{BHPYZ24b,BHPYZ24a,BHPYZ25}.

Let $L_n(k)$ be the cardinality of $\mathcal{L}_n(k)$. The value of $L_n(k)$ can be computed by the formula $\sum_{\lambda} f^{\lambda} f^{(k, \lambda)}$,
where $\lambda$ ranges over integer partitions of size $n$ with the largest part $\lambda_1 \leq k$, $(k,\lambda)$ is the integer partition obtained from $\lambda$ by adding a part of size  $k$, and $f^\lambda$ is the number of standard Young tableaux of shape $\lambda$. We are interested in the integer array 
$\{L_{n}(k)\}_{n \in \mathbb{N}, k \geq 1}$. It is easy to see that $L_n(1)=1$ and $L_{n}(2)=C_{n+1}$, the $(n+1)$-st Catalan 
number, where $C_n=\frac{1}{n+1}\binom{2n}{n}$. 
For $k=3$, the sequence 
$\{L_{n}(3)\}_{n \geq 0}$ has initial values $1, 3, 11, 47, 225, \cdots$. A searching at the On-Line Encyclopedia of Integer Sequences
\cite{OEIS} (OEIS) suggests that the sequence matches \href{https://oeis.org/A216947}{A216947} (after removing a ``1" at the very beginning), which counts  2-colored noncrossing set partitions of $[n+1]=\{1, 2, \dots, n+1\}$. The primary objective of the present paper is to prove this relation. 

First we introduce the necessary notations about $r$-colored noncrossing set partitions. 
 A \emph{partition} $P$ of $[n]$ is a set of
disjoint nonempty blocks whose union is $[n]$. Write $\mathrm{Arc}(P)$ for the
set of pairs $(i,j)$ lying in a common block of $P$ such that $j$ is the least
element of that block exceeding $i$.
The standard representation of $P$ is a graph whose vertex set is $[n]$ 
and whose edge set is $\mathrm{Arc}(P)$.
For example, 
  the standard representation  of $P=\{\{1, 3, 4,7 \}, \{2,5\}, \{6\}\}$  is 

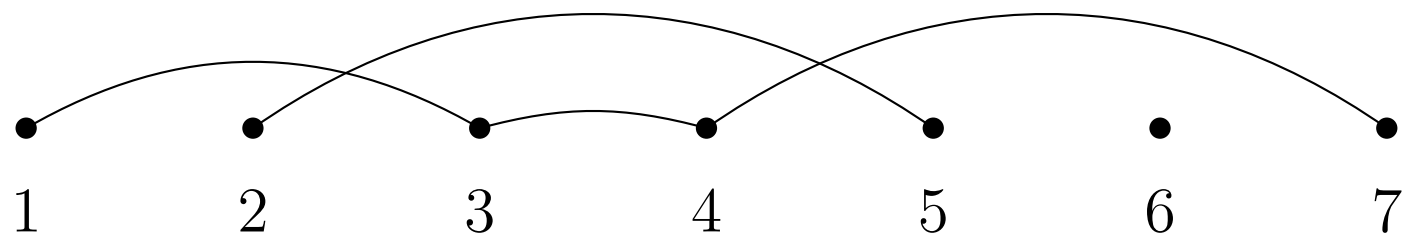
\begin{center} 
\begin{tikzpicture}[scale=1,
    every node/.style={circle, draw, minimum size=8mm, inner sep=0pt}
]

\foreach \x/\label in {
    0/1,
    1.5/2,
    3/3,
    4.5/4,
    6/5,
    7.5/6,
    9/7
}{
    \fill (\x,0) circle (2pt);
    \node[below=4pt, draw=none] at (\x,0) {\label};
}

\draw (0,0) to[bend left=30] (3,0);     
\draw (3,0) to[bend left=15] (4.5,0);   
\draw (4.5,0) to[bend left=35] (9,0);   
\draw (1.5,0) to[bend left=35] (6,0);   

\end{tikzpicture}
\end{center}

\begin{definition}[$r$-colored set partition]
For a fixed positive integer $r$, an \emph{$r$-colored partition} of $[n]$ is a
pair $\Lambda = (P, \varphi)$ consisting of a partition $P$ of $[n]$ together
with a map $\varphi : \mathrm{Arc}(P) \to [r]$ labeling each arc with one of $r$
colors. A \emph{$2$-colored set partition} is the case $r = 2$, i.e.\
$\varphi : \mathrm{Arc}(P) \to \{1, 2\}$.
\end{definition}

\begin{definition}[Colored crossing]
An $r$-colored set partition $\Lambda = (P, \varphi)$ has a \emph{$k$-crossing} if $P$ contains a sequence of arcs $\{(i_t, j_t)\}_{t \in [k]} \subseteq \mathrm{Arc}(P)$, all of the same color under $\varphi$, satisfying
\[
  i_1 < i_2 < \cdots < i_k < j_1 < j_2 < \cdots < j_k .
\]
Similarly, a sequence of arcs $\{(i_t, j_t)\}_{t \in [k]} \subseteq \mathrm{Arc}(P)$ of the same color under $\varphi$, satisfying
\[
i_1 < i_2 < \cdots < i_k < j_k < \cdots < j_2 < j_1
\]
is called a \emph{$k$-nesting}.

Let the \emph{crossing number} $\mathrm{cr}(\Lambda)$ (resp. the \emph{nesting number} $\mathrm{ne}(\Lambda)$) be the largest $k$ for which $\Lambda$ has a $k$-crossing (resp. $k$-nesting). We say $\Lambda$ is \emph{$k$-noncrossing} (resp. $k$-nonnesting) if $\mathrm{cr}(\Lambda) < k$ (resp. $\mathrm{ne}(\Lambda)<k$).  If $\mathrm{cr}(\Lambda) < 2$, we will simply say that $\Lambda$ is noncrossing.  Similarly for nonnesting. 
\end{definition}

It is a classical result that, for $r=1$ and $k=2$, the  numbers of noncrossing partitions  and  nonnesting partitions of $[n]$ are both equal to  the $n$-th Catalan number.   
In \cite{CDDSY}, Chen et.al. generalized this fact and proved that the statistics $\mathrm{cr}(P)$ and $\mathrm{ne}(P)$ have a symmetric joint distribution over all set partitions $P$ of $[n]$. Marberg \cite{Marberg2013} extended the symmetric joint distribution to 
$\mathrm{cr}(\Lambda)$ and $\mathrm{ne}(\Lambda)$, where $\Lambda$ ranges  over all $r$-colored set partitions  of $[n]$, and obtained various enumerative results. 
In particular, 
Marberg proved the $r$-colored non-crossing set partitions are in bijection with certain paths in $\mathbb{N}^r$.  When $r=2$, he gave a polynomial recurrence for the number of 2-colored noncrossing set partitions, which is now the sequence   
\href{https://oeis.org/A216947}{A216947} in the OEIS. 

The coincidence between the cardinalities of $\mathcal{L}_{n}(3)$ and the set of 
2-colored non-crossing set partitions of $[n+1]$ has been observed by Krishnan and Neville \cite{KrishnanNeville2020}  while studying families of permutations counted by certain Kostka numbers.  Krishnan and Neville  made the following conjecture. 

\begin{conjecture}[Krishanan \& Neville] \label{conj:KN} 
 Let $n \geq 0$ and $r \geq 1$. Then 
  \[
  L_{n}(r+1) = NC_2(n+1, r)
  \]
where     \[
   L_{n}(r+1)= |\{ \pi \in S_{n+1+r}: \ 12\cdots (r+1) \text{ is an LIS of $\pi$}\}|
    \]
 and     $NC_2(n+1, r)$ is the number of $r$-colored noncrossing 
    partitions of  $[n+1]$. 
\end{conjecture}

For $r=1$, both $L_n(2)$ and $NC_2(n+1, 1)$ equal the $(n+1)$-st Catalan number. 
It is not hard to check that the conjecture fails for $r \geq 3$; See Section 2. 
The main result of this paper is the proof of  Conjecture \ref{conj:KN} for $r=2$, which we establish by two different 
methods: a bijective proof  and an analytic proof.
 Explicitly, we prove  
\begin{theorem} \label{thm:Main}
    The number of 2-colored noncrossing set partitions of $[n+1]$ is equal to the number of 1234-avoiding permutations of length $n+3$ that  contain $123$ as a subsequence.
 \end{theorem}

The key ingredient of the bijective proof is the sequence of Baxter numbers, which counts the Baxter permutations and many other combinatorial objects.  We prove that 
both sequences considered in \Cref{thm:Main} 
are  binomial transforms of  the Baxter numbers. 

Let us recall the basic notations and  facts about permutation avoidance and 
Baxter numbers. A permutation $\sigma=\sigma_1 \cdots \sigma_k$ is a \emph{pattern} of $\pi=\pi_1 \dots \pi_n$ if and only if there exist integers $1\leq i_1 < \cdots < i_k \leq n$ such that $\pi_{i_1} \cdots \pi_{i_k}$ is order-isomorphic to $\sigma$. The subsequence $\pi_{i_1} \cdots \pi_{i_k}$  is called an occurrence of $\sigma$ in $\pi$. A permutation $\pi$ that
does not contain $\sigma$  as a pattern is said to avoid $\sigma$. 

A \emph{vincular} pattern is a generalization of an ordinary (classical) permutation pattern, in which some adjacent elements of the pattern are required to occur consecutively in position. The notion was introduced by Babson and
Steingr\'imsson~\cite{BabsonSteingrimsson2000}. A vincular pattern is written as an ordinary permutation pattern with additional dashes between some consecutive 
entries of $\sigma$, so that  an occurrence $\pi_{i_1} \cdots \pi_{i_k}$ of $\sigma$ must satisfy 
$i_{j+1} =i_j +1 $ whenever there is no dash between $\sigma_j$ and $\sigma_{j+1}$.  For example, $\pi$ contains the pattern $2-41-3$ if there are indices $i < j<j+1 <k$ such that $\pi_i \pi_{j} \pi_{j+1} \pi_k$ is order-isomorphic to $2413$, or equivalently,  $\pi_{j+1} < \pi_i < \pi_k < \pi_j$. 

We denote by $\mathrm{Av}(\sigma, \sigma', \dots, \sigma'')$ the set of permutations that simultaneously avoid $\sigma, \sigma', \dots, \sigma''$, and by 
$\mathrm{Av}_n(\sigma, \sigma', \dots, \sigma'')$ the set $\mathrm{Av}(\sigma, \sigma', \dots, \sigma'') \cap {S}_n$. 

Baxter permutations were introduced by Baxter~\cite{Baxter1964} and can be characterized in the vincular-pattern notation as follows:
\begin{definition}[Baxter Permutation]
    A permutation $\pi = \pi_1 \pi_2 \cdots \pi_n$ is a \emph{Baxter permutation} if it contains no subsequence forming either of the vincular patterns $2\text{-}41\text{-}3$ or $3\text{-}14\text{-}2$. 
    Explicitly, $\pi$ is Baxter if there are no indices
    $i < j < j+1 < k$ such that either
    \[
      \pi_{j+1} < \pi_i < \pi_k < \pi_j
      \qquad (\text{the } 2\text{-}41\text{-}3 \text{ pattern}),
    \]
    or
    \[
      \pi_j < \pi_k < \pi_i < \pi_{j+1}
      \qquad (\text{the } 3\text{-}14\text{-}2 \text{ pattern}).
    \]
\end{definition}    

Let $\mathrm{Baxter}(n)$ be the set of all Baxter permutations of $[n]$ and $B_n$ denote its cardinality. 
The Baxter numbers $\{B_n\}_{n \geq 0}$ are given in the OEIS sequence   
\href{https://oeis.org/A001181}{A001181}, with the initial values  $1, 1, 2, 6, 22, 92, \dots$, where the first entry is $B_0$.

Chung et al.~\cite{ChungGrahamHoggattKleiman1978} found an explicit formula for $B_n$ with $n \geq 1$ as 
\[
B_n = \sum_{k=0}^{n-1}
  \frac{\dbinom{n+1}{k}\dbinom{n+1}{k+1}\dbinom{n+1}{k+2}}
       {\dbinom{n+1}{1}\dbinom{n+1}{2}}.
\]
Viennot \cite{Viennot81} gave a combinatorial proof of this summation, showing that $k$ is the number of descents of a Baxter permutation. 
Dulucq and Guibert \cite{DulucqGuibert88} established a bijection between   Baxter permutations and  three non-intersecting paths in plane, which we will use in \Cref{sec:latticewalk_2_colored}. 
The following statement is adapted from Felsner et al.~\cite{FelsnerFusyNoyOrden2011}, where a lattice path is \emph{upright} if the steps are $N=(0,1)$ and $E=(1,0)$.

\begin{theorem}[Dulucq \& Guibert]  \label{thm:Baxter-NC}
    There is a bijection between Baxter permutations of length $n$ with $k$ descents and 
    noncrossing triples of upright lattice paths of length $n-1$ starting at $(0,2)$, $(1,1)$, $(2,0)$ and ending at $(k, n-k+1)$, $(k+1, n-k)$, $(k+2, n-k-1)$, for every  $k=0, \dots, n-1$. 
\end{theorem}

The rest of the paper is organized as follows. In \Cref{sec:fail}, we show that Conjecture \ref{conj:KN} fails at $r \geq 3$ by presenting explicit formulas for $L_n(r+1)$ and $NC_2(n+1, r)$  at $n=3$. In
\Cref{sec:latticewalk_2_colored},  we present lattice-walk representations of both 2-colored noncrossing set partitions 
and triples of noncrossing upright lattice paths. These representations  imply that 
the sequence $NC_2(n+1, 2)$ is the binomial transform of the Baxter numbers. 
In \Cref{sec:123-LIS}, we prove  that the numbers of 1234-avoiding permutations in which  $123$ is an LIS is also given by the binomial transform of the Baxter numbers, thereby  establishing  \Cref{thm:Main}. 
In \Cref{sec:analytic}, we present an analytic proof of \Cref{thm:Main}. The proof uses a bivariate generating function of 1234-avoiding permutations due to Bousquet-M\'elou \cite{BousquetMelou2003}; using Maple, we verify that the coefficients extracted from this generating function satisfy a recurrence for $NC_2(n+1, 2)$ given by Marberg \cite{Marberg2013}. We conclude the paper in \Cref{sec:extensions} with 
a  discussion of combinatorial extensions and more interpretations for some related  sequences.

\section{The conjecture fails at $r \geq 3$.} \label{sec:fail} 
\begin{figure}[htbp]
  \centering
  \begin{tikzpicture}[
  vtx/.style={circle,fill=black,inner sep=1.0pt},
]
    \def\xs{0.42}      
    \def\dx{3}       
    \def\rowh{1.2}     

    \node at (-1.5, 1) {Enumeration};
    \node at (5, 1) {Partitions};
    
    \draw (-3,0.5) -- (10.5,0.5);
    \node at (-1.5,0) {$1$};
    \begin{scope}[shift={(1,0)}]\foreach \i in {1,2,3,4}{\node[vtx](a\i)at(\i*\xs,0){};}\end{scope}
    
    \draw (-3,-\rowh+0.5) -- (10.5,-\rowh+0.5);
    \node at (-1.5,-\rowh) {$6r$};

    \begin{scope}[shift={(1+0*\dx,-\rowh)}]\foreach \i in {1,2,3,4}{\node[vtx](e\i)at(\i*\xs,0){};}
    \draw[thick](e1)to[bend left=57](e2);\end{scope}
    \begin{scope}[shift={(1+1*\dx,-\rowh)}]\foreach \i in {1,2,3,4}{\node[vtx](c\i)at(\i*\xs,0){};}
    \draw[thick](c2)to[bend left=57](c3);\end{scope}
    \begin{scope}[shift={(1+2*\dx,-\rowh)}]\foreach \i in {1,2,3,4}{\node[vtx](b\i)at(\i*\xs,0){};}
    \draw[thick](b3)to[bend left=57](b4);\end{scope}
    \begin{scope}[shift={(1+0*\dx,-2*\rowh)}]\foreach \i in {1,2,3,4}{\node[vtx](f\i)at(\i*\xs,0){};}
    \draw[thick](f1)to[bend left=69](f3);\end{scope}
    \begin{scope}[shift={(1+1*\dx,-2*\rowh)}]\foreach \i in {1,2,3,4}{\node[vtx](d\i)at(\i*\xs,0){};}
    \draw[thick](d2)to[bend left=69](d4);\end{scope}
    \begin{scope}[shift={(1+2*\dx,-2*\rowh)}]\foreach \i in {1,2,3,4}{\node[vtx](g\i)at(\i*\xs,0){};}
    \draw[thick](g1)to[bend left=81](g4);\end{scope}
    
    \draw (-3,-3*\rowh+0.6) -- (10.5,-3*\rowh+0.6);
    \node at (-1.5,-3*\rowh) {$6r^{2}$};
    
    \begin{scope}[shift={(1+0*\dx,-3*\rowh)}]\foreach \i in {1,2,3,4}{\node[vtx](m\i)at(\i*\xs,0){};}
    \draw[thick](m1)to[bend left=57](m2);\draw[thick](m2)to[bend left=57](m3);\end{scope}
    
    \begin{scope}[shift={(1+1*\dx,-3*\rowh)}]\foreach \i in {1,2,3,4}{\node[vtx](h\i)at(\i*\xs,0){};}
    \draw[thick](h2)to[bend left=57](h3);\draw[thick](h3)to[bend left=57](h4);\end{scope}
    
    \begin{scope}[shift={(1+2*\dx,-3*\rowh)}]\foreach \i in {1,2,3,4}{\node[vtx](k\i)at(\i*\xs,0){};}
    \draw[thick](k1)to[bend left=57](k2);\draw[thick](k3)to[bend left=57](k4);\end{scope}

    \begin{scope}[shift={(1+0*\dx,-4*\rowh)}]\foreach \i in {1,2,3,4}{\node[vtx](q\i)at(\i*\xs,0){};}
    \draw[thick](q1)to[bend left=57](q2);\draw[thick](q2)to[bend left=69](q4);\end{scope}
    
    \begin{scope}[shift={(1+1*\dx,-4*\rowh)}]\foreach \i in {1,2,3,4}{\node[vtx](l\i)at(\i*\xs,0){};}
    \draw[thick](l1)to[bend left=69](l3);\draw[thick](l3)to[bend left=57](l4);\end{scope}
    
    \begin{scope}[shift={(1+2*\dx,-4*\rowh)}]\foreach \i in {1,2,3,4}{\node[vtx](p\i)at(\i*\xs,0){};}
    \draw[thick](p1)to[bend left=81](p4);\draw[thick](p2)to[bend left=57](p3);\end{scope}

    \draw (-3,-5*\rowh+0.6) -- (10.5,-5*\rowh+0.6);
    \node at (-1.5,-5*\rowh) {$r(r-1)$};
    \begin{scope}[shift={(1,-5*\rowh)}]\foreach \i in {1,2,3,4}{\node[vtx](s\i)at(\i*\xs,0){};}
    \draw[thick](s1)to[bend left=69](s3);\draw[thick](s2)to[bend left=69](s4);\end{scope}
    
    \draw (-3,-6*\rowh+0.5) -- (10.5,-6*\rowh+0.5);
    \node at (-1.5,-6*\rowh) {$r^{3}$};
    \begin{scope}[shift={(1,-6*\rowh)}]\foreach \i in {1,2,3,4}{\node[vtx](t\i)at(\i*\xs,0){};}
    \draw[thick](t1)to[bend left=57](t2);\draw[thick](t2)to[bend left=57](t3);\draw[thick](t3)to[bend left=57](t4);\end{scope}
    \draw (-3,-7*\rowh+0.6) -- (10.5,-7*\rowh+0.6);
    
\end{tikzpicture}
  \caption{The noncrossing set partitions of $[4]$, grouped by arc structures}
  \label{fig:rcolored-n-3}
\end{figure}
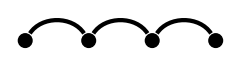

We show that Conjecture \ref{conj:KN} 
 of Krishnan and Neville fails for $r \geq 3$ by comparing the two sequences at $n = 3$. The number of $r$-colored noncrossing set partitions of $[n+1]$, for any fixed $n$, is a polynomial in $r$ of degree $n$. In particular, for $n=3$ the polynomail is  $r^3 + 7r^2 + 5r + 1$, as computed by Marberg \cite[Example 4.5]{Marberg2013}.  Figure~\ref{fig:rcolored-n-3} shows the enumeration of each underlying partition grouped by the arc structure.

\vspace{5pt}

On the other hand, the number of permutations of $[n+r+1]$ having $12\cdots(r+1)$ as an LIS  admits a sum-expression, 
\[
 L_{n}(r+1)=  \bigl|\{\sigma \in S_{n+r+1} : 12\cdots(r+1)\text{ is an LIS}\}\bigr|
  = \sum_{\substack{\lambda \vdash n\\ \lambda_1 \le r+1}}  f^{\lambda}\, f^{(r+1,\lambda)},
\] 
where $f^{\lambda}$ is the number of standard Young tableaux of shape $\lambda$,  and $(r+1,\lambda)$ is the integer partition obtained from $\lambda$ by adding a part of size $r+1$ to $\lambda$, provided that $\lambda_1 \leq r+1$. This follows from the Robinson-Schensted correspondence $\sigma \mapsto (P,Q)$, which sends a permutation of $[n+r+1]$ to a pair of standard Young tableaux of a common shape $\mu \vdash n+r+1$. By Schensted's theorem, the length of the longest increasing subsequence of $\sigma$ equals the first-row length $\mu_1$, so requiring $12\cdots(r+1)$ to be an LIS forces $\mu = (r+1,\lambda)$ for some $\lambda \vdash n$ and fixes the first row of the insertion tableau $P$ to be exactly $1,2,\dots,r+1$. The remaining entries of $P$ then form a standard Young tableau of shape $\lambda$ with $\lambda_1 \leq r+1$, contributing $f^{\lambda}$ choices, while the recording tableau $Q$ ranges over all $f^{\mu}$ standard Young tableaux of shape $\mu=(r+1,\lambda)$. Summing the product over $\lambda$ yields the identity. 

\begin{figure}[htbp]
    \centering
    \begin{tikzpicture}[
      lbl/.style={font=\small}, scale=0.8,
    ]
        \def\cs{0.42}       
        \def\rowh{2.4}      
        \def\Lx{-5}       
        \def\Rx{8.5}        
        \def\shapex{1.3}    
        \def\bigw{3.05}     
    
        \node[lbl,anchor=west] at (\Lx+1.2,+1)
        {Enumeration};
        \node[lbl,anchor=west] at (\Lx+6.6,+1)
        {$\lambda$};
        \node[lbl,anchor=west] at (\Lx+9.8,+1)
        {$(r+1, \lambda)$};
     
        \draw (\Lx,0.6) -- (\Rx,0.6);
        \node[lbl,anchor=west] at (\Lx+0.5,-0.5)
          {$1\cdot\dfrac{(r+4)(r+3)(r-1)}{6}$};
        \begin{scope}[shift={(\shapex,-0.2)}]
            \foreach \j in {0,1,2}{\draw (\j*\cs,0) rectangle ++(\cs,-\cs);}
    
            \begin{scope}[xshift=3cm]
                \draw (0,0) rectangle ++(\bigw,-\cs);
                \node[lbl] at (0.5*\bigw,-0.5*\cs) {\scriptsize $r+1$};
                \foreach \j in {0,1,2}{\draw (\j*\cs,-\cs) rectangle ++(\cs,-\cs);}
            \end{scope}
        \end{scope}
     
        \draw (\Lx,-\rowh+0.7) -- (\Rx,-\rowh+0.7);
        \node[lbl,anchor=west] at (\Lx+1,-\rowh-0.5)
          {$2\cdot\dfrac{(r+4)(r+2)r}{3}$};
        \begin{scope}[shift={(\shapex,-\rowh+0.1)}]
            \foreach \j in {0,1}{\draw (\j*\cs,0) rectangle ++(\cs,-\cs);}
            \draw (0,-\cs) rectangle ++(\cs,-\cs);
            
            \begin{scope}[xshift=3cm]
                \draw (0,0) rectangle ++(\bigw,-\cs);
                \node[lbl] at (0.5*\bigw,-0.5*\cs) {\scriptsize $r+1$};
                \foreach \j in {0,1}{\draw (\j*\cs,-\cs) rectangle ++(\cs,-\cs);}
                \draw (0,-2*\cs) rectangle ++(\cs,-\cs);
            \end{scope}
        \end{scope}
     
        \draw (\Lx,-2*\rowh+0.7) -- (\Rx,-2*\rowh+0.7);
        \node[lbl,anchor=west] at (\Lx+0.5,-2*\rowh-0.5) {$1\cdot\dfrac{(r+3)(r+2)(r+1)}{6}$};
        \begin{scope}[shift={(\shapex,-2*\rowh+0.3)}]
            \foreach \i in {0,1,2}{\draw (0,-\i*\cs) rectangle ++(\cs,-\cs);}
            
            \begin{scope}[xshift=3cm]
                \draw (0,0) rectangle ++(\bigw,-\cs);
                \node[lbl] at (0.5*\bigw,-0.5*\cs) {\scriptsize $r+1$};
                \draw (0,-\cs) rectangle ++(\cs,-\cs);
                \draw (0,-2*\cs) rectangle ++(\cs,-\cs);
                \draw (0,-3*\cs) rectangle ++(\cs,-\cs);
            \end{scope}
        \end{scope}
        \draw (\Lx,-3*\rowh+0.7) -- (\Rx,-3*\rowh+0.7);
     
    \end{tikzpicture}
    \caption{The three shape pairs $(\lambda, (r{+}1,\lambda))$ for $\lambda \vdash 3$, together with their contributions $f^{\lambda}\,f^{(r+1,\lambda)}$ to the number of permutations of $[r+4]$ having $(1,2,\dots,r+1)$ as an LIS. } 
    \label{fig:lis-n-3}
\end{figure}
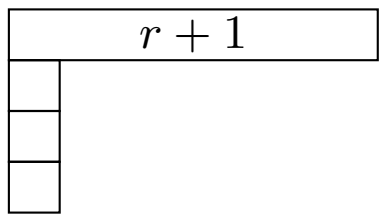

Let $n=3$, and hence, $n+r+1=r+4$. 
By the hook length formula,  the number of permutations of $[r+4]$ having $12\cdots(r+1)$ as an LIS  is $r^3+6r^2+8r-1$. Figure~\ref{fig:lis-n-3} shows how this enumeration breaks down into three pairs of shapes $(\lambda, \mu)$. 

 Then, the difference between $NC_2(4, r)$  and $L_3(r+1)$ is 
\[
    (r^3 + 7r^2 + 5r + 1) - (r^3+6r^2+8r-1) = (r-1)(r-2).
\]
Since $(r-1)(r-2) > 0$ for all $r \geq 3$, the two numbers $NC_2(n+1, r)$ and $L_n(r+1)$ differ at $n = 3$, and
hence, the conjecture fails for every $r \geq 3$.

\section{Lattice-Walk Representation of 2-Colored Noncrossing set partitions}
\label{sec:latticewalk_2_colored}

Let $A_n=NC_2(n+1)$ be the number of $2$-colored noncrossing partitions of $[n+1]$. The initial values of $A_n$, starting from $A_0=1$, are 
\[
    \{A_n\}_{n \geq 0} = 1, 3, 11, 47, 225, 1173, 6529, \dots.
\]
A $2$-colored set partition of $[n+1]$ can be represented as an arc diagram on $n+1$ vertices, labeled $1$ to $n+1$, with $2$-colored arcs. Each vertex is of one of four types: it only opens an arc, it only closes an arc, it closes an arc and opens another, or it is an isolated vertex (no incident arcs).
For example, the vertices 1, 7, 3 and 6 are of these four types, respectively. 

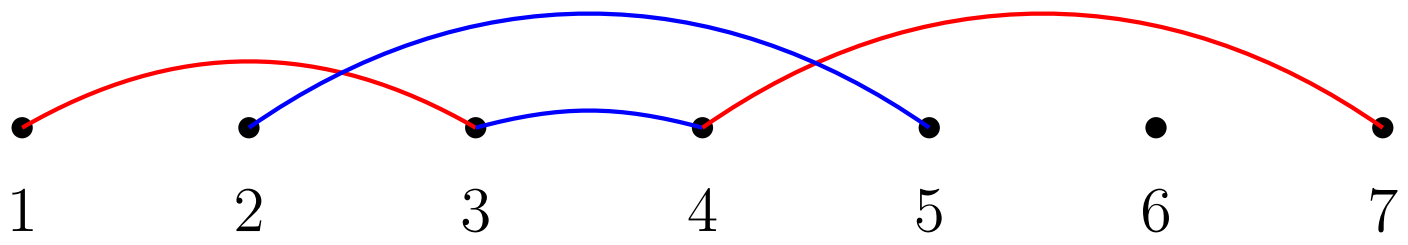
\begin{center} 
\begin{tikzpicture}[scale=1,
    every node/.style={circle, draw, minimum size=8mm, inner sep=0pt}
]

\foreach \x/\label in {
    0/1,
    1.5/2,
    3/3,
    4.5/4,
    6/5,
    7.5/6,
    9/7
}{
    \fill (\x,0) circle (2pt);
    \node[below=4pt, draw=none] at (\x,0) {\label};
}

\draw[red,thick] (0,0) to[bend left=30] (3,0);     
\draw[blue,thick] (3,0) to[bend left=15] (4.5,0);   
\draw[red,thick] (4.5,0) to[bend left=35] (9,0);   
\draw[blue,thick] (1.5,0) to[bend left=35] (6,0);   

\end{tikzpicture}
\end{center}

In this section we show how  $2$-colored noncrossing set partitions are related to Baxter numbers. To describe this relationship, we use the lattice-walk representation of $2$-colored noncrossing set partitions. This representation was  first given  by Marberg~\cite[Theorem 1.6]{Marberg2013},  following from a bijection between $r$-colored set partitions of $[n]$ and vacillating tableaux of length $2n$ in the lattice $\mathbb{Y}^r$, where $\mathbb{Y}$ is the Young's lattice. The shapes of the tableaux then characterize the crossing and nesting numbers of the corresponding $r$-colored set partition.  Restricting to noncrossing set partitions, there is a more direct proof,  
which we give below.

\begin{theorem}
\cite{Marberg2013}
\label{thm:r-nc-walk}
    Let $e_i$ be the $i$-th unit coordinate vector in $\mathbb{R}^r$. 
    For $n\geq 0$, there is a bijection between $r$-colored  noncrossing set partitions of $[n+1]$ and lattice walks of length $n$ in  $\mathbb{N}^r$ that start and end at $(0,0)$, 
     using $(r+1)^2$ steps given by $\pm e_i$ for $i \in [r]$, 
     $e_i-e_j$ for $i \neq j$, and $r+1$ distinct zero steps.     
\end{theorem}
\begin{proof} 
Given a $r$-colored noncrossing set partition of $[n+1]$, read the vertices left to right, $1$ through $n+1$. At each vertex $k$, record the $r$-tuple $(open_1, \dots, open_r)_k$, where $open_i$ for $i \in [r]$ is the number of color-$i$ arcs that are currently open --- that is, arcs of color $i$ that have started before $k$ but have not yet closed at the vertex $k$. In particular, both vertex $1$ and vertex $n+1$ are assigned $(0,\dots, 0)$: no arc starts before vertex $1$, and every arc reaching vertex $n+1$ closes there. In addition, $open_i$ is nonnegative. 
In passing from vertex $k-1$ to vertex $k$, the difference $\Delta_k := (open_1, \dots, open_r)_k - (open_1, \dots, open_r)_{k-1}$ is determined by two contributions: the arc whose left endpoint is $k-1$, and the arc whose right endpoint is $k$. Explicitly, $\Delta_k$ are given by
\[
\Delta_k =
\begin{cases}
  +e_i  & k-1 \text{ opens an arc of color } i,\ k \text{ closes no arc,} \\
  -e_i  & k-1 \text{ opens no arc,}\ k \text{ closes an arc of color } i, \\
  e_i -e_j & k-1 \text{ opens an arc of color } i  ,\ k \text{ closes an arc of color } j,   \\
  (0,0)  & k-1 \text{ opens no arc,}\ k \text{ closes no arc,} \\
   (0,0)^i   & k-1 \text{ opens an arc of color } i,\ k \text{ closes an arc of color } i, \\
\end{cases} 
\]
Altogether there are   $(r+1)^2$ steps: $2r$ of the form $\pm e_i$, 
$r(r-1)$ of the form $e_i-e_j$ for $i\neq j$, and $r+1$ distinct zero steps. 

Conversely, given a walk $\{\Delta_k\}_{k=1}^n$ of length $n$, we can uniquely recover the $r$-colored set partition of $[n+1]$ by determining the arcs and their colors as follows. A vertex $k$ is the opening of an arc of color $i$ if and only if  $\Delta_{k+1} = e_i, e_i-e_j$, or $(0,0)^i$. It is the closing of an arc of color $i$ if and only if $\Delta_k=-e_i, e_j-e_i$, or $(0,0)^i$. 
Once we know all the openings and closings of arcs of color $i$, there is a unique way to match these openings and closings so that the 
resulting arcs are noncrossing. 
\end{proof} 

\vanish{ \[
\Delta_j =
\begin{cases}
  (+1, 0)  & j-1 \text{ opens color } 1,\ j \text{ closes no arc,} \\
  (0, +1)  & j-1 \text{ opens color } 2,\ j \text{ closes no arc,} \\
  (-1, 0)  & j-1 \text{ opens no arc,}\ j \text{ closes color } 1, \\
  (0, -1)  & j-1 \text{ opens no arc,}\ j \text{ closes color } 2, \\
  (0, 0)   & j-1 \text{ opens no arc,}\ j \text{ closes no arc,} \\
  (+1, -1) & j-1 \text{ opens color } 1,\ j \text{ closes color } 2, \\
  (-1, +1) & j-1 \text{ opens color } 2,\ j \text{ closes color } 1, \\
  (0, 0)   & j-1 \text{ opens color } 1,\ j \text{ closes color } 1, \\
  (0, 0)   & j-1 \text{ opens color } 2,\ j \text{ closes color } 2. \\
\end{cases}
\]
}

Specializing to $r=2$, we have:
\begin{corollary} \label{cor:nc-walk}
    For $n\geq 0$, there is a bijection between $2$-colored  noncrossing set partitions of $[n+1]$ and lattice walks of length $n$ in the quarter plane $\mathbb{N}^2$ that start and end at $(0,0)$, taking steps in the set 
    $\{ N, S, W, E, NW, SE\}$ along with {three} distinct zero steps. 
\end{corollary}
\begin{proof}
  When $r=2$, $\mathbb{N}^r$ is the quarter plane $\mathbb{N}^2$, and the $(r+1)^2$ steps are exactly the steps 
  $E=e_1, W=-e_1, N=e_2, S=-e_2, NW=e_2-e_1$, $SE=e_1-e_2$, with three distinct zero steps $(0,0), (0,0)^1, (0,0)^2$ .    
\end{proof}

Next we show that the Baxter numbers also count certain lattice paths in 
$\mathbb{N}^2$ and are hence connected to the sequence 
$\{A_n\}_{n\geq 0}$  via a binomial transform. 
For notational convenience, we work with the shifted Baxter number $B^s_n := B_{n+1}$ so that $\{B^s_n\}_{n \ge 0} = 1, 2, 6, 22, 92, \dots$ with $B^s_0=1$ and $B^s_1=2$. 

\begin{lemma}
\label{lemma_baxter_walk}
    For $n \geq 0$, there is a bijection between Baxter permutations of length $n+1$ and lattice walks of length $n$ in the quarter plane $\mathbb{N}^2$ that start and end at $(0,0)$, taking steps in the set $\{N, S, E, W, NW, SE\}$ along with two distinct zero steps.  
\end{lemma}
\begin{proof} 
   By Theorem \ref{thm:Baxter-NC}, 
    a Baxter permutation of length $n+1$ can be represented by a triple $(P_1, P_2, P_3)$ of non-intersecting upright lattice paths, each with $n$ steps, where $P_1$ is from $(0,2)$ to $(k,\, n-k+2)$, $P_2$ is from $(1,1)$ to $(k+1,\, n-k+1)$, and $P_3$ is from $(2,0)$ to $(k+2,\, n-k)$, where $k$ is the number of descents of the Baxter permutation. After $j$ steps, let the paths $P_1, P_2, P_3$ be at $(x_1(j), y_1(j))$, $(x_2(j), y_2(j))$, and $(x_3(j), y_3(j))$, respectively. Note that $x_i(j) + y_i(j) = 2 + j$ for all $i \in \{1, 2, 3\}$ because the points lie on the line $y = -x + 2 + j$. Define a pair $(X, Y)=(X(j), Y(j))_{j=0}^n$ by letting
    \[
    (X, Y) = \big(x_2 - x_1 - 1, x_3 - x_2 - 1\big).
    \]
    (Each variable is a function on $j$. ) 
    We then have a bijection between Baxter permutations and the lattice walks of $(X,Y)$. First, $(X, Y)$ starts and ends at $(0,0)$, as one checks by evaluating at the endpoints of $P_1, P_2, P_3$. In addition, $P_1, P_2, P_3$ are non-intersecting, which implies that  $x_1(j) < x_2(j) < x_3(j)$ for all $j$. Hence, $X(j) \geq 0$ and $Y(j) \geq 0$, i.e., $(X(j), Y(j)) \in \mathbb{N}^2$. Since each path moves either up or right, 
    when $j$ increases by $1$, every $x_i$ either stays the same or increases by $1$. Here, we define $\Delta(x) := (\Delta x_1, \Delta x_2, \Delta x_3)$. As the three paths step independently, $\Delta(x)$ has 8 different cases. Therefore, $(X, Y)$, moving in the direction $(\Delta x_2-\Delta x_1, \Delta x_3-\Delta x_2)$,  has the the following  steps:
    \[
        (X, Y) \text{ moves in step }
        \begin{cases}
            N &\text{ if } \Delta(x) = (0,0,1)\\
            S &\text{ if } \Delta(x) = (1,1,0)\\
            E &\text{ if } \Delta(x) = (0,1,1)\\
            W &\text{ if } \Delta(x) = (1,0,0)\\
            NW &\text{ if } \Delta(x) = (1,0,1)\\
            SE &\text{ if } \Delta(x) = (0,1,0)\\
            z_1 &\text{ if } \Delta(x) = (0,0,0)\\ 
            z_2 &\text{ if } \Delta(x) = (1,1,1),
        \end{cases}
    \]
    where $z_1, z_2$ are two distinct zero steps. The direction $(X,Y)$ moves is uniquely determined by $\Delta(x)$. Therefore,  given a lattice walk $(X, Y)$ of length $n$ using steps 
    $\{N, S, E, W, NW, SE\}$ and two distinct zero steps, we can uniquely recover the sequence $\Delta(x)$ from how $(X,Y)$ moves and construct path $P_i$ from the increments $\Delta x_i$: path $P_i$ moves right if $\Delta x_i = 1$, and up otherwise.

\end{proof}

\begin{remark}
The result that Baxter numbers count the $8$-step lattice walks in
the quadrant plane $\mathbb{N}^2$ is known in 
\cite[Prop.20]{Burrill-2016} with a similar argument. 
For comparison with Theorem \ref{thm:r-nc-walk} we include  the whole proof here.  
This result is also mentioned in 
\cite[Theorem 4.4]{Bostan-TWZ22}, which studied sequences arisen from representation theory of the simple algebraic group $SL(3)$.  Several approaches of the proof are suggested in \cite{Bostan-TWZ22},  
including  computing analytic formula and recurrence relation, 
using bijection built on rectangular semistardard tableaux, 
hesitating  tableaux which end with a single row partition, and the branching rule between representations of  $G_2$ and $SL(3)$. 
We will have more discussion on combinatorial interpretations of  $A_n$, $B_n^s$, and related sequences in \Cref{sec:extensions}. 
\end{remark} 

Combining the above lattice-walk interpretations for $A_n$ and $B^s_n$, we have

\begin{theorem}
    The number of $2$-colored noncrossing set partitions of $[n+1]$ is the binomial transform of the shifted Baxter numbers. Explicitly, 
    \[
        A_{n} = \sum_{k=0}^n \binom{n}{k} B^s_{k}
    \]
\end{theorem}
\begin{proof}
    This proof comes from their representations with ${\mathbb{N}^2}$-lattice walks. Walks from Baxter permutations have only $2$ zero steps, whereas those from $2$-colored noncrossing set partitions have $3$. The extra zero step in each position is precisely what introduces the binomial factor relating $A_{n}$ and $B^s_n = B_{n+1}$.
\end{proof}

\section{1234-avoiding permutations and Baxter permutations} \label{sec:123-LIS}

 1234-avoiding permutations are 
 permutations containing no increasing subsequence of length $4$. 
 A useful tool of studying pattern-avoiding permutations is to construct a generating tree, in which each node carries an integer label, computed recursively via a rewriting rule. In \cite{West95}, 
 West  constructed  a generating tree for 1234-avoiding permutations, with each node  labeled by a pair of integers. 
This double-labeling leads to a functional equation, which  was further analyzed by 
 Bousquet-M{\'e}lou \cite{BousquetMelou2003} using the kernel method. 

\begin{definition}[The function lis] 
For a permutation     $\pi = \pi_1\pi_2\cdots\pi_{n} \in S_{n}$ 
and a position $i \in [n]$, let
  $\mathrm{lis}(i)$ be the length of the longest increasing subsequence 
  of $\pi$  ending at position $i$. 
Equivalently, 
\[
\text{lis}(i) = 1 + \max\{\text{lis}(j) : j < i,\ \pi_j < \pi_i\}
\]
with $\max\emptyset = 0$. The permutation $\pi$ is  {1234-avoiding} if and only if $\mathrm{lis}(i) < 4$ for all $i$.
\end{definition}

We are concerned with the subset $\mathcal{L}_n(3)$  of 1234-avoiding permutations in ${S}_{n+3}$, of which each element contains 123 as an LIS. 
We start with West's generating tree for the 
 the class of $1234$-avoiding permutations: from the root $\emptyset$, each permutation is grown by inserting a new largest value into every position that preserves $\text{lis}(i) < 4$ for all possible position $i$. We consider the subtree rooted at the node $123$. Then, for each $n \geq 0$, $L_n(3)$ is the number of permutations at level $n$ of the subtree rooted at $123$ and $L_0(3) = 1$.

For each permutation $\pi \in S_n$ let $f_2(\pi) = \min\{i : \text{lis}(i) = 2 \}$
and $f_3(\pi) = \min\{i : \text{lis}(i) = 3 \}$. 
In the case that there is no $i$ with lis$(i)=2$, let $f_2(\pi)=n+1$. Similarly for $f_3(\pi)$. 
The pair $(f_2, f_3)$ is
the label of $\pi$ defined by West \cite{West95}.  We modify the label slightly. To a permutation  $\pi \in \mathcal{L}_{n}(3)$, we associate to it the pair $(p,q)$, where $p = f_2 - 1$ and $q = f_3 - f_2$. Inserting the new largest value before $\pi_1$ increases $p$ by 1 while preserving  $q$, which corresponds to the edge $(p,q) \rightarrow (p+1, q)$ in the generating tree. 
Similarly, one can insert the new largest value right before $\pi_2, \pi_3, \dots, \pi_{1+p+q}$ to generate 1234-avoiding permutations at the next level. 
Hence, the number of children of $\pi$ with label $(p,q)$ is $p+q+1$. Rooting the tree at the node $123$ with label $(1,1)$, the passage from $\mathcal{L}_{n}(3)$ to $\mathcal{L}_{n+1}(3)$ is governed by the rewriting rule:
\begin{align} \label{eq:rewriting}
    (p,q)\ \longrightarrow\
    &\underbrace{(p+1,\,q)}_{\text{insert before } \pi_1}\,; \nonumber \\
    &\underbrace{(1,\,q+p),\,(2,\,q+p-1),\,\dots,\,(p,\,q+1)}_{\text{insert right before $\pi_2$ to $\pi_{p+1}$ }}\,; \nonumber \\
    &\underbrace{(p,\,1),\,(p,\,2),\,\dots,\,(p,\,q)}_{\text{insert right before $\pi_{p+2}$ to $\pi_{1+p+q}$ }}.
\end{align}

\begin{example}
    The node $4123$ (with label $(2,1)$) has the $2+1+1 = 4$ children
$54123,\,45123,\,41523,\,41253$, with labels $(3,1),(1,3),(2,2),(2,1)$.
\end{example}

\begin{figure}[htbp]
  \centering
    \begin{tikzpicture}[
      scale=0.7, transform shape,
      font=\small,
      perm/.style={draw, rounded corners=2pt, inner sep=3pt, minimum height=7mm},
      lbl/.style={font=\scriptsize\itshape},
      edge1/.style={-{Latex[length=2mm]}, black},
      level1/.style={edge1},
      level2/.style={edge1},
      level3/.style={edge1},
    ]
     
    \node[perm] (r) at (-1.4,0) {$123$};
    \node[lbl,above=0.5pt of r] {$(1,1)$};
    \node[left=18mm of r, font=\bfseries] {$n=0$};
    
    \node[perm] (a) at (-7.4,-3) {$4123$};
    \node[perm] (b) at (-1.4,-3) {$1423$};
    \node[perm] (c) at ( 4.6,-3) {$1243$};
    \node[lbl,right=0.5pt of a] {$(2,1)$};
    \node[lbl,right=0.5pt of b] {$(1,2)$};
    \node[lbl,right=0.5pt of c] {$(1,1)$};
    \node[left=6mm of a, font=\bfseries, xshift=-6mm] {$n=1$};
     
    \draw[level1] (r) -- (a);
    \draw[level2] (r) -- (b);
    \draw[level3,red] (r) -- (c);
     
    \def\yb{-6.2}
    \node[perm] (n1)  at (-9.6,\yb) {$54123$};   \node[lbl,below=0.5pt of n1]{$(3,1)$};
    \node[perm] (n2)  at (-8.0,\yb) {$45123$};   \node[lbl,below=0.5pt of n2]{$(1,3)$};
    \node[perm] (n3)  at (-6.4,\yb) {$41523$};   \node[lbl,below=0.5pt of n3]{$(2,2)$};
    \node[perm] (n4)  at (-4.8,\yb) {$41253$};   \node[lbl,below=0.5pt of n4]{$(2,1)$};
    \node[perm] (n5)  at (-3.0,\yb) {$51423$};   \node[lbl,below=0.5pt of n5]{$(2,2)$};
    \node[perm] (n6)  at (-1.4,\yb) {$15423$};   \node[lbl,below=0.5pt of n6]{$(1,3)$};
    \node[perm] (n7)  at ( 0.2,\yb) {$14523$};   \node[lbl,below=0.5pt of n7]{$(1,1)$};
    \node[perm] (n8)  at ( 1.8,\yb) {$14253$};   \node[lbl,below=0.5pt of n8]{$(1,2)$};
    \node[perm] (n9)  at ( 3.6,\yb) {$51243$};   \node[lbl,below=0.5pt of n9]{$(2,1)$};
    \node[perm] (n10) at ( 5.2,\yb) {$15243$};   \node[lbl,below=0.5pt of n10]{$(1,2)$};
    \node[perm] (n11) at ( 6.8,\yb) {$12543$};   \node[lbl,below=0.5pt of n11]{$(1,1)$};
    \node[left=6mm of n1, font=\bfseries, xshift=-2mm] {$n=2$};
     
    \draw[level1] (a) -- (n1);
    \draw[level2] (a) -- (n2);
    \draw[level2] (a) -- (n3);
    \draw[level3,red] (a) -- (n4);
    \draw[level1] (b) -- (n5);
    \draw[level2] (b) -- (n6);
    \draw[level3] (b) -- (n7);
    \draw[level3,red] (b) -- (n8);
    \draw[level1] (c) -- (n9);
    \draw[level2] (c) -- (n10);
    \draw[level3,red] (c) -- (n11);
     
    \end{tikzpicture}

  \caption{The generating tree of $\mathcal{L}_{n}(3)$ for $n=0$ to $n=2$.}
  \label{fig:gentree}
\end{figure}
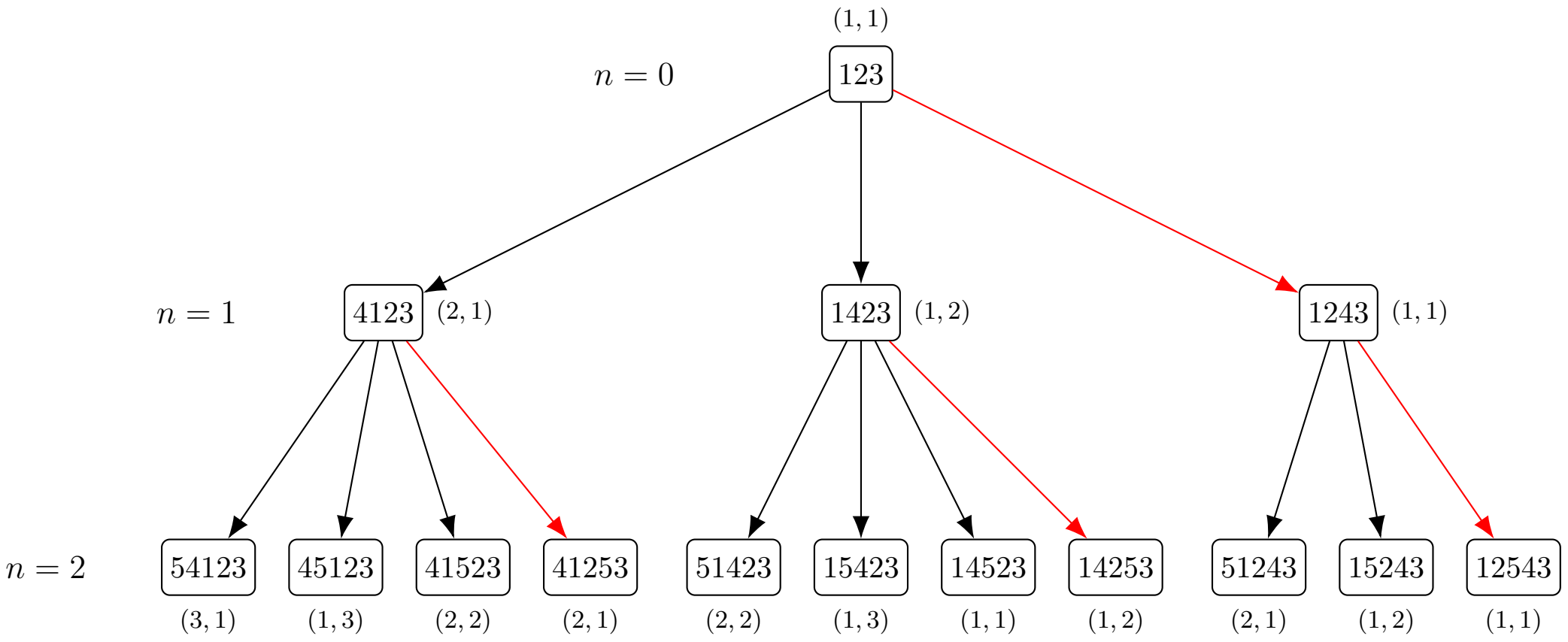

\Cref{fig:gentree} shows the first 3 levels of the generating tree of $\bigcup_{n\geq 0} \mathcal{L}_n(3)$, which is the subtree of $1234$-avoiding permutations rooted at $123$. Note the the number of nodes
at these three levels are $1, 3, 11$. Each node is a permutation labeled by $(p,q)$, and edges are insertions of the new largest value $n+4$ at level $n$.

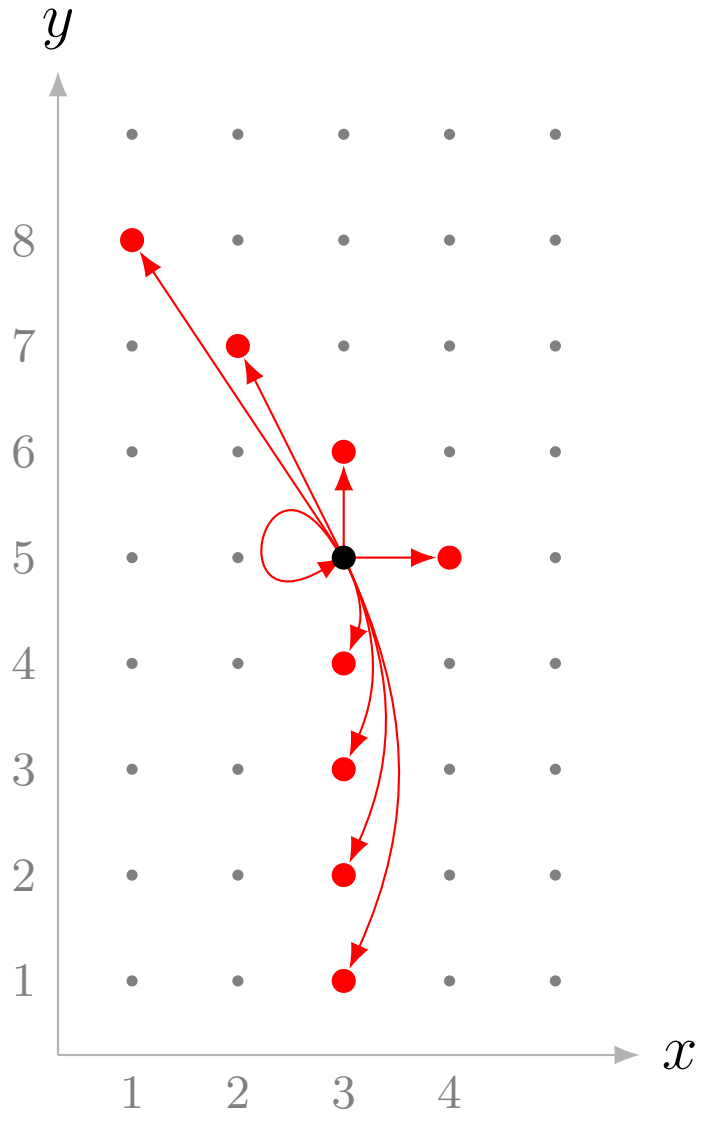
\begin{figure}[htbp]
    \centering
    \begin{tikzpicture}[
      >=Latex,
      parentdot/.style={circle, fill=black, inner sep=1.6pt},
      childdot/.style={circle, fill=red, inner sep=1.6pt},
      line/.style={->, red},
      redge/.style={->, red, bend left=25}, scale=0.7,
    ]
      
    \def\xmax{5.8}\def\ymax{9.6}
    \draw[->, gray!60] (0.3,0.3) -- (\xmax,0.3) node[right, black]{$x$};
    \draw[->, gray!60] (0.3,0.3) -- (0.3,\ymax) node[above, black]{$y$};
    \foreach \x in {1,2,3,4}{\node[below, gray, font=\scriptsize] at (\x,0.3){\x};}
    \foreach \y in {1,2,3,4,5,6,7,8}{\node[left, gray, font=\scriptsize] at (0.3,\y){\y};}

    \foreach \x in {1,...,5}
  \foreach \y in {1,...,9}
    \fill[gray] (\x,\y) circle (1.5pt);
     
    \coordinate (P) at (3,5);
     
    \node[childdot] (a1) at (3,1){};
    \node[childdot] (a2) at (3,2){}; 
    \node[childdot] (a3) at (3,3){};
    \node[childdot] (a4) at (3,4){}; 
    \node[childdot] (a6) at (3,6){}; 
    \node[childdot] (b1) at (4,5){};
    \node[childdot] (c1) at (2,7){};
    \node[childdot] (c2) at (1,8){}; 
     
    \draw[redge] (P) to (a1);
    \draw[redge] (P) to (a2);
    \draw[redge] (P) to (a3);
    \draw[redge] (P) to (a4);
    \draw[line] (P) to (a6);
    \draw[line] (P) to (b1);
    \draw[line] (P) to (c1);
    \draw[line] (P) to (c2);
    \draw[->, red, >=Latex] (P) ++(-0.05,0.05)to[out=120, in=210, looseness=50] (P);
     
    \node[parentdot] at (P){};
     
    \end{tikzpicture}    
    \caption{A parent $(p,q)= (3,5)$ in black dot and the rewriting rule in red lines in the generating tree of 1234-avoiding permutations rooted at $123$. }
    \label{fig:placeholder}
\end{figure}

The generating tree of all 1234-avoiding permutations rooted as $123$   can also be understood as walks in a directed graph $D=(V, E)$, where the vertex set of $G$ is $\{ (x,y) \in \mathbb{N}^2:  x \geq 1, y \geq 1\}$, and there is a directed edge from 
$(i,j)$ to $(i', j')$ if and only if $(i,j) \rightarrow (i',j')$ in  the re-writing rule \eqref{eq:rewriting}.  Figure \ref{fig:placeholder} shows the directed edges coming from a vextex in this digraph. In this model $L_n(3)$ is the number of $n$-step walks in $D$ starting from $(1,1)$.

We define a subset $\mathcal{L}'_{n}(3) \subseteq \mathcal{L}_{n}(3)$
which consists of  all the $n$-step walks from $(1,1)$ in $D$  without using any loops. In other words, the generating tree of permutations in $\bigcup_{n\geq 0} \mathcal{L}'_{n}(3)$ is obtained from that of $\bigcup_{n\geq 0}  \mathcal{L}_{n}(3)$ by removing the last branch (indicated by the red arrows in Figure~\ref{fig:gentree}). 
Equivalently,  a node $(p,q)$ has no child labeled $(p,q)$ in the rewriting rule \eqref{eq:rewriting}.   Hence $ \bigcup_{n\geq 0}  \mathcal{L}'_{n}(3)$ is given by the generating tree of 1234-avoiding permutations rooted at $123$ (labeled by $(1,1)$)  with the rewriting rule:
\begin{align} \label{eq:rewriting2}
    (p,q)\ \longrightarrow\
    &(1,\,q+p),\,(2,\,q+p-1),\,\dots,\,(p,\,q+1), (p+1, q)\,; \nonumber \\
    &(p,\,1),\,(p,\,2),\,\dots,\,(p,\,q-1).
\end{align}
Explicitly, a permutation $\pi $ is in $\mathcal{L}'_{n}(3)$  if and only if  it is in $\mathcal{L}_n(3)$ and there is no $i \in [n+2]$ such that both $\lis(i)=3$ and $\lis(i+1)=3$. Alternatively, we can describe $\mathcal{L}'_n(3)$ by permutation-avoidance. 

\begin{proposition} \label{prop:b'_n}
$\mathcal{L}'_n(3)$ consists of all permutations $\pi \in {S}_{n+3}$ such that  $123$   is an LIS of $\pi$, 
and $\pi$ has no subsequence forming the vincular pattern $1-2-43$.
\end{proposition}

Letting $B'_n = |\mathcal{L}'_{n}(3)|$. Clearly we have 
\[
    L_n(3) = \sum_{k=0}^n \binom{n}{k} B'_{n-k}.
\]

\begin{theorem} \label{thm:b_n'-baxter}
    There is a bijection between the set $\mathcal{L}'_n(3)$ and the Baxter permutations of $[n+1]$. Consequently, 
    $B_n'=B_n^s$, the shifted Baxter number. 
\end{theorem}
 The proof follows from a series of bijections, as stated in the following propositions.

\begin{proposition} \label{prop:BouvelGuibert}
    The set $\bigcup_{n\geq 0} \mathcal{L}'_n(3)$ and 
    $\mathrm{Av}(2-14-3, 2-41-3)$ can be characterized by the same generating tree. Consequently. 
    there is a bijection between $\mathcal{L}'_n(3)$ and $\mathrm{Av}_{n+1}(2-14-3, 2-41-3)$. 
\end{proposition}
\begin{proof}
    In \cite[Theorem 4.1]{bouvel2012} Bouvel and Guibert gave a generating tree for the set 
    $\mathrm{Av}(2-14-3,2-41-3)$. It starts with the root permutation $1$, which is labeled by $(2,0)$, and the rewriting rule is  
    \begin{align*} 
    (r,s)\ \longrightarrow\
    &(2,\,r+s-1),\,(3,\,q+p-2),\,\dots,\,(r+1,\,s); \nonumber \\
    &(r,\,0),\,(r,\,1),\,\dots,\,(r,\,s-1).
\end{align*}
    Comparing with the generating tree \eqref{eq:rewriting2}  and letting $(p,q)=(r-1, s+1)$, we found that 
    $\bigcup_{n \geq 0} \mathcal{L}'_n(3)$  and $\mathrm{Av}(2-14-3, 2-41-3)$ have the same generating tree,  and hence, 
    $\mathcal{L}'_n(3)$ and $\mathrm{Av}_{n+1}(2-14-3, 2-41-3)$ 
    are in one-to-one correspondence with each other.    
\end{proof}

The set $\mathrm{Av}(2-14-3,2-41-3)$ is not the class of Baxter permutations, but it is  equi-enumerated with the  Baxter permutations, following from two results, one by  Reading \cite{Rea05} and Giraudo \cite{Giraudo2012}, and the other by Aval et al.~\cite{Aval2023BaxterTLT}.  We outline these results and their proofs below.

Both results involve twisted Baxter permutations. A twisted Baxter permutation is a permutation which avoids patterns $2-41-3$ and $3-41-2$. Let $TB_n$ be the set of twisted Baxter permutations of length $n$. 

\begin{proposition} \cite{Giraudo2012}  \label{prop:Bn_TBn}
    There is a bijection between Baxter permutations of length $n$ and $TB_n$. 
\end{proposition}
\begin{proof}[Sketch of the proof] 
In \cite{Rea05} Reading constructed a Hopf algebra by a lattice congruence of permutohedron whose equivalence classes are indexed by twisted Baxter permutations. In fact, the minimal elements of the equivalence classes are exactly twisted Baxter permutations. 
Giraudo~\cite{Giraudo2012} gave a new construction of the same Hopf algebra and showed that each equivalence class contains exactly one twisted Baxter permutation and one Baxter permutation.  
\end{proof} 

The second result is due to Aval et al. \cite[Observation 28]{Aval2023BaxterTLT}. 
For a permutation  $\pi=\pi_1 \cdots \pi_n $, its reverse is $\pi^r=\pi_n \cdots \pi_1$. Then 
\begin{proposition} \cite{Aval2023BaxterTLT} \label{prop:transform}
     A permutation $\pi$ is a twisted Baxter permutation if and only if the reverse of $\pi^{-1}$ is in $\mathrm{Av}(2-14-3, 2-41-3)$. 
     It follows that the map $\pi \rightarrow (\pi^{-1})^r$ is  
     a bijection from $TB_n$ onto $\mathrm{Av}_n(2-14-3, 2-41-3)$. 
\end{proposition}
\begin{proof} 
  The proof follows from three observations. 
\begin{enumerate}
    \item 
    \[  \pi \in TB_n =\mathrm{Av}(2-41-3, 3-41-2) \]
    if and only if 
    \[\pi^{-1} \in \mathrm{Av}(\bar{3}-1-4-{2}, \bar{3}-4-1-{2}),
    \]
    where a number $3$  has a bar  in the pattern $3-1-4-2$ or $3-4-1-2$   means that if $\pi_{i_1} \pi_{i_2} \pi_{i_3} \pi_{i_4}$ is an occurrence of one of these  patterns in $\pi$, then $\pi_{i_1}=\pi_{i_4}+1$. 
    \item Claim: $\mathrm{Av}(\bar{3}-1-4-{2}, \bar{3}-4-1-{2}) =\mathrm{Av}(3-14-2, 3-41-2)$. 
    
    We show that 
    a permutation contains  a pattern $\bar{3}-1-4-2$ if and only if it contains a pattern $3-14-2$. 
    Suppose $\pi$ contains an occurrence $\pi_{i_1} \pi_{i_2} \pi_{i_3} \pi_{i_4}$, which is a pattern of $3-1-4-2$ and $\pi_{i_1}=\pi_{i_4}+1. $
    From $j=[i_2, i_3]$,  find the smallest index $k$ such that $\pi_k < \pi_{i_4}$ and $\pi_{k+1} > \pi_{i_1}$. Such a $k$ must exist and $\pi_{i_1} \pi_{k} \pi_{k+1} \pi_{i_4}$ is a pattern $3-14-2$. 

    Conversely, suppose $\pi$ contains an occurrence $\pi_{i_1} \pi_{i_2} \pi_{i_2+1} \pi_{i_4}$, which is a pattern of $3-14-2$. Let $k$ grows from 
     $\pi_{i_4}$ to $\pi_{i_1}$, there must be a value such that $k$ appears on the right of position $i_2+1$ while $k+1$ appears on the left of position $i_2$. This gives a pattern $\bar{3}-1-4-2$. 

    Similarly, a permutation contains a pattern $\bar{3}-4-1-2$ if and only if it contains a pattern $3-41-2$.  This proves the claim. 

    \item $\pi \in \mathrm{Av}(3-14-2, 3-41-2)$ if and only if $\pi^r \in \mathrm{Av}(2-14-3, 2-41-3)$.    
\end{enumerate}
\end{proof} 

\vanish{
Giraudo~\cite{Giraudo2012} showed the bijection $TB_n \longleftrightarrow B^s_{n-1}$ by using Baxter equivalence classes. Each equivalence class contains exactly one Baxter permutation. Twisted Baxter permutations coincide with minimal elements of Baxter equivalence classes of permutations and each equivalence class has exactly one minimal element. By combining the results, we obtain the bijection $B'_n \longleftrightarrow B^s_n$. From this bijection, we obtain the main result 
that there is a bijection between 2-colored noncrossing set partitions and 123-LIS permutations. i.e. $A_n \longleftrightarrow C_n$. 
} 

Combining Propositions \ref{prop:BouvelGuibert}, \ref{prop:Bn_TBn} and \ref{prop:transform}, we obtain   a bijection from the set $\mathcal{L}'_n(3)$  onto Baxter permutations of $[n+1]$ and prove Theorem \ref{thm:b_n'-baxter}.

\begin{proof}[Proof of \Cref{thm:Main}]
    In the model of walks in the digraph $D$, walks in 
    $\mathcal{L}_n(3)$ are obtained from those in $\mathcal{L}'_n(3)$ by adding loops. On the other hand,  by Corollary \ref{cor:nc-walk} and Lemma \ref{lemma_baxter_walk},  2-colored noncrossing set partitions of  $[n+1]$ are represented by lattice walks in $\mathbb{N}^2$ of length $n$ from the origin to itself with the 9 steps  $\{N, S, E, W, NW, SE, (0,0), (0,0)^1, (0,0)^2\}$,
    while Baxter permutations of $[n+1]$ are represented by those with only 8 steps, 
    $\{N, S, E, W, NW, SE,  (0,0)^1, (0,0)^2\}$, (we identify $z_1$ with $(0,0)^1$, and $z_2$ with $(0,0)^2$. )

    Via Theorem \ref{thm:b_n'-baxter}, there is a bijection between $\mathcal{L}'_n(3)$ and $Baxter_{n+1}$, which gives  a bijection between the set of loopless walks of length $n$ from $(1,1)$  in $D$  and the set of $\{N, S, E, W, NW, SE, (0,0)^1, (0,0)^2\}$-walks of length $n$ from the origin to itself  in $\mathbb{N}^2$.  
    Identifying a loop-step in walks in $D$ with the  
    zero-step $(0,0)$ in walks in $\mathbb{N}^2$, we get a bijection between
    $\mathcal{L}_n(3)$ and the set of $\{N, S, E, W, NW, SE, (0,0), (0,0)^1, (0,0)^2\}$-walks of length $n$ from the origin to itself in $\mathbb{N}^2$, and the latter is in bijection with the set of 
       2-colored noncrossing set partitions of $[n+1]$.  

\end{proof}

\section{An analytic proof}\label{sec:analytic}

In this section we present an analytic proof of Theorem~\ref{thm:Main}. Using the generating function of Bousquet-M\'elou~\cite{BousquetMelou2003}, we obtain a finite sum for $L_n(3)$ and verify in Maple that it satisfies the recurrence for $NC_2(n+1, 2)$ given by  Marberg~\cite{Marberg2013}.

For $\pi\in \mathrm{Av}_m(1234)$, as in \Cref{sec:123-LIS}, let  $f_3(\pi)=\min\{i: \mathrm{lis}(i)=3\}$, i.e., $f_3(\pi)$ is the leftmost position at which an occurrence of the pattern $123$ ends, with $f_3(\pi)=m+1$ if $\pi$ avoids $123$. Define
\[
F(t,v)=\sum_{n\geq0}\ \sum_{\pi\in \mathrm{Av}_n(1234)}t^n v^{f_3(\pi)}.
\]
For $3\leq m\leq n$, the coefficient $[t^n v^m]F(t,v)$ counts the $1234$-avoiding permutations in ${S}_n$ for which $m$ is the leftmost position ending an occurrence of $123$. In particular, $[t^n v^3]F(t,v)$ counts those satisfying $\pi_1<\pi_2<\pi_3$.

To relate $F(t,v)$ to $L_n(3)$, recall that $\mathcal{L}_n(3)$ consists of the $1234$-avoiding permutations in ${S}_{n+3}$ containing the subsequence $123$. Since $\pi^{-1}_i$ is the position of the entry $i$ in $\pi$, the permutation $\pi$ contains the subsequence $123$ if and only if
\[
\pi^{-1}_1<\pi^{-1}_2<\pi^{-1}_3,
\]
or equivalently, $f_3(\pi^{-1})=3$. Taking inverses preserves $1234$-avoidance, so $\pi\mapsto\pi^{-1}$ gives a bijection between $\mathcal{L}_n(3)$ and the permutations counted by $[t^{n+3}v^3]F(t,v)$. Therefore,
\begin{equation}\label{eq:L-F-relation}
L_n(3)=[t^{n+3}v^3]F(t,v),\qquad n\geq0.
\end{equation}

For a Laurent polynomial $H(x)$, let $H_{\geq0}(x)$ denote the polynomial part of $H(x)$. We apply this notation coefficientwise to a power series in $t$. Bousquet-M\'elou~\cite[Theorem~12]{BousquetMelou2003} gives a series $A(t;x)$ with Laurent polynomial coefficients such that
\begin{equation}\label{eq:F-A-relation}
F(t,1+x)=1+[x^0]A(t;x)+\frac{x}{t}A_{\geq0}(t;x),
\end{equation}
where 
\[
A(t;x) = \frac{\bar x ^2 (1-2t \bar{x} -t-x+xt)}{2(1-t-t\bar{x})} \sqrt{\frac{1-t\bar{x}-5t-4xt}{1-t-t\bar{x}}},
\]
and $\bar{x}=1/x$. 

The coefficient calculation in the proof Theorem 9 of \cite[p.20]{BousquetMelou2003} gives, for $N\geq1$,
\begin{equation}\label{eq:A-coefficient}
[t^N]A(t;x)=\frac{(1+x^{-1})^N}{Nx^3}\sum_{k=1}^{N}\binom{N}{k}\binom{2k-2}{k-1}x^k\left(\frac{k}{2(2k-3)}+x^2-x\right).
\end{equation}

Set $N=n+4$. Since the first two terms in \eqref{eq:F-A-relation} are independent of $v$ after substituting $x=v-1$, and the last contains a factor $t^{-1}$, we obtain
\begin{equation}\label{eq:L-from-A}
L_n(3)=L_{N-4}(3)=[v^3]\left((v-1)\bigl([t^N]A_{\geq 0}(t;x)\bigr)\big|_{x=v-1}\right),\qquad N\geq4.
\end{equation}

Expand $(1+x^{-1})^N=\sum_{h=0}^{N}\binom{N}{h}x^{-h}$ in \eqref{eq:A-coefficient} and set $i=k-h$. After taking the polynomial part and multiplying by $x$, only $i\geq3$ can contribute to $v^3$. For $i\geq3$,
\[
\begin{aligned}
&[v^3]\left(\frac{k}{2(2k-3)}(v-1)^{i-2}+(v-1)^i-(v-1)^{i-1}\right)\\
&\qquad=(-1)^{i+1}\left(\frac{k}{2(2k-3)}\binom{i-2}{3}+\binom{i-1}{3}+\binom{i}{3}\right).
\end{aligned}
\]
Hence \eqref{eq:L-from-A} leads to
\begin{equation}\label{eq:alternating-sum}
\begin{split}
L_{N-4}(3)={}&\frac{1}{N}\sum_{k=3}^{N}\binom{N}{k}\binom{2k-2}{k-1}\sum_{i=3}^{k}(-1)^{i+1}\binom{N}{k-i}\\
&\hspace{10mm}\times\left(\frac{k}{2(2k-3)}\binom{i-2}{3}+\binom{i-1}{3}+\binom{i}{3}\right).
\end{split}
\end{equation}

The following identity evaluates the inner sum in \eqref{eq:alternating-sum}.

\begin{lemma}\label{lem:alternating-convolution}
For $N\geq4$, $3\leq k\leq N$, and $a\in\{0,1,2\}$,
\[
\sum_{i=3}^{k}(-1)^{i+1}\binom{N}{k-i}\binom{i-a}{3}=(-1)^a\binom{N-4}{k-a-3}.
\]
\end{lemma}

\begin{proof}
The terms with $i<a+3$ vanish. Set $i=a+3+h$, where $h\geq0$. Then
\[
\begin{aligned}
\sum_{i\geq3}(-1)^{i+1}\binom{i-a}{3}z^i
&=(-1)^a z^{a+3}\sum_{h\geq0}(-1)^h\binom{h+3}{3}z^h\\
&=\frac{(-1)^a z^{a+3}}{(1+z)^4}.
\end{aligned}
\]
Multiplying by $(1+z)^N$ and taking the coefficient of $z^k$ gives
\[
\begin{aligned}
\sum_{i=3}^{k}(-1)^{i+1}\binom{N}{k-i}\binom{i-a}{3}
&=(-1)^a[z^{k-a-3}](1+z)^{N-4}\\
&=(-1)^a\binom{N-4}{k-a-3}.
\end{aligned}
\]
\end{proof}

Applying Lemma~\ref{lem:alternating-convolution} to \eqref{eq:alternating-sum} gives the following formula.

\begin{proposition}\label{prop:single-sum}
For $N\geq4$, put
\begin{equation}\label{eq:single-sum-polynomial}
P(N,k)=k(k-3)(k-4)+2(2k-3)(N-k+1)(N-2k+3).
\end{equation}
Then
\begin{equation}\label{eq:L-single-sum}
\begin{split}
L_{N-4}(3)={}&\frac{1}{2N^2(N-1)(N-2)(N-3)}\sum_{k=3}^{N}\frac{(N-k+2)(N-k+3)}{2k-3}\\
&\hspace{10mm}\times\binom{N}{k}\binom{N}{k-3}\binom{2k-2}{k-1}P(N,k).
\end{split}
\end{equation}
\end{proposition}

\begin{proof}
Apply Lemma~\ref{lem:alternating-convolution} with $a=2,1,0$ to the three terms of the inner sum in \eqref{eq:alternating-sum}. We obtain
\begin{equation}\label{eq:L-three-binomial-terms}
\begin{split}
L_{N-4}(3)={}&\frac{1}{N}\sum_{k=3}^{N}\binom{N}{k}\binom{2k-2}{k-1}\\
&\quad\times\left(\frac{k}{2(2k-3)}\binom{N-4}{k-5}-\binom{N-4}{k-4}+\binom{N-4}{k-3}\right).
\end{split}
\end{equation}

To combine the three terms in parentheses, set $D=N(N-1)(N-2)(N-3)$. For $3\leq k\leq N$, cancellation of factorials gives
\begin{align*}
\frac{\binom{N-4}{k-5}}{\binom{N}{k-3}}&=\frac{(k-3)(k-4)(N-k+2)(N-k+3)}{D},\\
\frac{\binom{N-4}{k-4}}{\binom{N}{k-3}}&=\frac{(k-3)(N-k+1)(N-k+2)(N-k+3)}{D},\\
\frac{\binom{N-4}{k-3}}{\binom{N}{k-3}}&=\frac{(N-k)(N-k+1)(N-k+2)(N-k+3)}{D}.
\end{align*}
Factoring out
\[
\frac{(N-k+2)(N-k+3)}{D}\binom{N}{k-3}
\]
from the parentheses in \eqref{eq:L-three-binomial-terms} leaves
\[
\begin{aligned}
&\frac{k(k-3)(k-4)}{2(2k-3)}-(k-3)(N-k+1)+(N-k)(N-k+1)\\
&\qquad=\frac{k(k-3)(k-4)}{2(2k-3)}+(N-k+1)(N-2k+3)\\
&\qquad=\frac{P(N,k)}{2(2k-3)}.
\end{aligned}
\]
Substituting this expression into \eqref{eq:L-three-binomial-terms} gives \eqref{eq:L-single-sum}, since
\[
\frac{1}{2ND}=\frac{1}{2N^2(N-1)(N-2)(N-3)}.
\]
\end{proof}

Marberg~\cite[Theorem~1.7]{Marberg2013} proved that $NC_2(n+1,2)$ satisfies a second-order recurrence, with initial values $NC_2(1,2)=1$ and $NC_2(2,2)=3$. To prove Theorem~\ref{thm:Main}, it therefore suffices to show that $L_n(3)$ satisfies the same recurrence and initial values. We verify this in the following proposition.

\begin{proposition}\label{prop:L-recurrence}
For $n\geq0$, we have
\begin{equation}\label{eq:L-recurrence}
\begin{split}
(n+5)(n+6)L_{n+2}(3)&-2(5n^2+36n+61)L_{n+1}(3)\\
&+9(n+1)(n+4)L_n(3)=0.
\end{split}
\end{equation}
The initial values are $L_0(3)=1$ and $L_1(3)=3$.
\end{proposition}

\begin{proof}
With $N=n+4$, the recurrence is equivalent to
\[
9N(N-3)L_{N-4}(3)-2(5N^2-4N-3)L_{N-3}(3)+(N+1)(N+2)L_{N-2}(3)=0.
\]
Substitute \eqref{eq:L-single-sum} into the left-hand side. The three sums, with parameters $N$, $N+1$, and $N+2$, can be extended to the common range $3\leq k\leq N+2$, since the additional terms vanish.

To express the three sums using the same binomial factors, we use
\begin{align*}
&\binom{N}{k}\binom{N}{k-3}=\frac{(N-k+1)(N-k+2)(N-k+4)(N-k+5)\binom{N+2}{k}\binom{N+2}{k-3}}{(N+1)^2(N+2)^2},\\
&\binom{N+1}{k}\binom{N+1}{k-3}=\frac{(N-k+2)(N-k+5)\binom{N+2}{k}\binom{N+2}{k-3}}{(N+2)^2}.
\end{align*}
Using these identities and combining the factors outside the sums in \eqref{eq:L-single-sum}, we obtain
\begin{equation}\label{eq:combined-recurrence-sum}
\begin{split}
&9N(N-3)L_{N-4}(3)
-2(5N^2-4N-3)L_{N-3}(3)
+(N+1)(N+2)L_{N-2}(3)\\
&\quad=
\sum_{k=3}^{N+2}
\frac{(N-k+4)(N-k+5)\binom{N+2}{k}\binom{N+2}{k-3}
\binom{2k-2}{k-1}E(N,k)}{2N(N-1)(N-2)(N+1)^2(N+2)^2(2k-3)},
\end{split}
\end{equation}
where
\begin{equation}\label{eq:recurrence-polynomial}
\begin{split}
E(N,k)={}&9(N-k+1)(N-k+2)^2(N-k+3)P(N,k)\\
&-2(5N^2-4N-3)(N-k+2)(N-k+3)P(N+1,k)\\
&+(N+1)^2(N-2)(N+2)P(N+2,k).
\end{split}
\end{equation}
Expanding $E(N,k)$ and evaluating the sum on the right-hand side of \eqref{eq:combined-recurrence-sum} symbolically in Maple gives zero. The code for this verification is given in Appendix~\ref{app:maple-verification}. This proves \eqref{eq:L-recurrence}. The initial values follow from \eqref{eq:L-single-sum}.
\end{proof}

Thus $L_n(3)$ and $NC_2(n+1,2)$ satisfy the same recurrence and initial values. Since $(n+5)(n+6)\neq0$ for $n\geq0$, the recurrence determines all subsequent values uniquely. Hence
\[
L_n(3)=NC_2(n+1,2),\qquad n\geq0,
\]
proving Theorem~\ref{thm:Main}.

\vspace{1cm} 

\section{Combinatorial Extensions} \label{sec:extensions}

Bostan et al.~\cite{Bostan-TWZ22} studied four quadrant sequences associated to the representation theory of the simple algebraic group $SL(3)$. The four sequences 
are related by binomial transforms; these are listed in Table~\ref{tab:quadrant} with their OEIS numbers, where the last sequence is exactly $A_n$ discussed in  \Cref{sec:latticewalk_2_colored}. 
 Note that the sequences 
 \href{https://oeis.org/A001181}{A001181}
 and 
 \href{https://oeis.org/A216947}{A216947}
 in OEIS have an extra $1$ 
   at the very beginning. 
Below 
we denote these sequences by  $Q_n, P_n, B^s_n$ and $A_n$.  
Concretely,  they count the lattice walks of length $n$ in the quarter plane $\mathbb{N}^2$ that start and end at $(0,0)$, taking steps in the six directions $N, S, E, W, NW, SE$ along with 0, 1, 2, 3 distinct zero steps, respectively. 
Consequently, the relation $f_n=\sum_k \binom{n}{k} g_k$ holds for the 
pairs $(f_n, g_n)=(A_n, B_n^s), (B_n^s, P_n)$, and $(P_n, Q_n)$.

\begin{table}[h]
    \centering
    \scalebox{1}{
        \begin{tabular}{c|rrrrrrrrr|c}
        $\mathbf{OEIS}$ & 0 & 1 & 2 & 3 & 4 & 5 & 6 & 7 & 8 & Sequence\\
        \hline
        \href{https://oeis.org/A151366}{A151366} & 1 & 0 & 2  & 2  & 12  & 30   & 130  & 462   & 1946 & $Q_n$ \\
        \href{https://oeis.org/A236408}{A236408} & 1 & 1 & 3  & 9  & 33  & 131  & 561  & 2535  & 11971 & $P_n$ \\
        \href{https://oeis.org/A001181}{A001181} & 1 & 2 & 6  & 22 & 92  & 422  & 2074 & 10754 & 58202 & $B^s_n$ \\
        \href{https://oeis.org/A216947}{A216947} & 1 & 3 & 11 & 47 & 225 & 1173 & 6529 & 38265 & 233795 & $A_n$ \\
        \end{tabular}
    }
    
    \caption{The four quadrant sequences shown in~\cite{Bostan-TWZ22} and their OEIS tags. 
    }
    
    \label{tab:quadrant}
\end{table}

In this section we discuss new combinatorial representations involving the above four sequences, in terms of set partitions, pattern-avoiding permutations, semistandard Young tableaux, cubical graphs, 
certain Kostka numbers, and non-elliptic $sl_3$ webs.

\subsection{Subsets of 2-colored noncrossing set partitions and 1234-avoiding permutations} \ 

Our first result gives another interpretation of the Baxter numbers.    

\begin{proposition}
The  Baxter number $B_{n+1}=B^s_n$ 
    counts the permutations in $\mathcal{L}_n(3)$ with no 
    adjacent pair of the form $(i+1, i)$. 
\end{proposition} 
\begin{proof}


    Assume $\sigma\in\mathcal{L}_n(3)$ has exactly $k$ consecutive pairs of the form $(i+1,i)$. These pairs group the positions of $\sigma$ into maximal blocks $(j,j-1,\dots,i)$ of decreasing consecutive values. Compress each block to its last entry $i$ and standardize; call the result $\tau$.  
    For example, given $\sigma = (10,9,8,1,7,6,2,5,4,3)$ with $k = 5$ consecutive pairs, after compression we get $(8,1,6,2,3)$, whose standardization is $\tau = (5,1,4,2,3)$.
    
    Compression removes exactly $k$ entries, hence $\tau$ belongs to $S_{n-k+3}$. After compression, the surviving entries form a subsequence of $\sigma$ and standardization preserves relative order. Therefore, $\tau$ is  $1234$-avoiding. Since $1,2,3$ increase in $\sigma$, neither $21$ nor $32$ occurs in $\sigma$, so none of $1,2,3$ is deleted in the compression. Therefore, $123$ is still an LIS and $\tau\in\mathcal{L}_{n-k}(3)$. Moreover $\tau$ has no pair $(i+1,i)$. For if it has such a pair $(i+1,i)$,  then before the  standardization and the compression, the maximal block $(j, j-1, \dots, i)$ should have had $j+1$ right before $j$, which contradicts the maximality of the block.
    
    Hence ${L}_n(3)=\sum_k\binom{n}{k}f_{n-k}$, where $f_m$ counts the
    elements of $\mathcal{L}_m(3)$ with no adjacent pair  of the form $(i+1,i)$. Comparing with
    ${L}_n(3)=\sum_k\binom{n}{k}B_{n-k+1}$ and inverting gives
    $f_n=B_{n+1}$.
\end{proof}

The next result follows from Corollary \ref{cor:nc-walk}. 
Since removing a zero step from the step set corresponds to an inverse
binomial transform, each of the sequences $Q_n$,
$P_n$, $B^s_n$ counts a different subset of $2$-colored noncrossing set partitions. 

\begin{proposition}
\begin{enumerate}
    \item The sequence $B^s_n$ counts the $2$-colored noncrossing set partitions 
    of $[n+1]$ in which there is no $i \in [n]$ with $i = \max B$ and $i+1 = \min B'$ for two different blocks $B$, $B'$.

    The sequence $B_n^s$ also counts the $2$-colored noncrossing set partitions of $[n+1]$ which contains no $i$ such that $(i, i+1)$ is an arc of color 1. 
    
    \item The sequence $P_n$ counts the $2$-colored noncrossing set partitions of $[n+1]$ in which no block contains two consecutive integers $i$, $i+1$ for all $i \in [n]$.
    \item The sequence $Q_n$ counts the $2$-colored noncrossing set partitions of $[n+1]$ in which no block contains two consecutive integers $i$, $i+1$, and in which there is no $i \in [n]$ with $i = \max B$ and $i+1 = \min B'$ for two distinct blocks $B$, $B'$.
\end{enumerate}
    
\end{proposition}
\begin{proof}
        For each pair $(i,i+1)$, consider the following three  types of occurrences in a 2-colored noncrossing set partition: 
    \begin{enumerate}[label=(\roman*)]
 \item  $i=\max B$ and $i+1=\min B'$ for two distinct blocks $B$ and $B'$;
 \item  $(i,i+1)$ is an arc of color 1;
\item 
$(i,i+1)$ is an arc of color 2.
\end{enumerate} 
Given a $2$-colored noncrossing set partition $\pi$ of $[n+1]$, suppose there are $k$ pairs of $(i, i+1)$ of the three types. For each pair, contracting the vertices $i$ and $i+1$ into one and removing the arc between them (if there is one), we get a $2$-colored noncrossing set partition $\pi'$  on $[n-k+1]$   with no two consecutive vertices of any of the $3$ types.

Fix $m$ types from the above list, for $m \subseteq \{0,1,2,3\}$.  
  Given a $2$-colored noncrossing set partition of $[n-k+1]$ with no $(i,i+1)$ of any of the $3$ types, 
  we construct 2-colored noncrossing set partitions $\pi$  with no pair $(i, i+1)$ of the fixed $m$ types. 
  Choose $k$ vertices from $[n-k+1]$ with repetition allowed, double the vertex and  assign each doubled pair one of the $3-m$ allowed types. Explicitly, 
 assume the vertex $i$ is chosen, the doubling process is:
  \begin{enumerate}
      \item Add a new vertex, say $i'$, immediately after $i$, and replace any arc $(i,j)$ where $i < j$ with a new arc $(i', j)$ of the same color.  
      \item Between the vertices $i$ and $i'$, 
      if the allowed type is type (i), do nothing; 
      for type (ii),  add an arc of color 1;  for type (iii), add an arc of color 2.  
  \end{enumerate}
  (If a vertex $i$ is chosen multiple times, each time there is a new vertex $i'$ created.)   
  This recovers every $2$-colored noncrossing set partition of $[n+1]$ with exactly $k$ such pairs, each exactly once, and there are $(3-m)^k\binom{n}{k}$ choices.

 Hence, for the $2$-colored noncrossing set partitions of $[n+1]$ with no $(i,i+1)$ of any of the $m$ types, enumerated by $f_{n,m}$, we have 
    \[
        f_{n,m} = \sum_{k=0}^n\binom{n}{k}(3-m)^k f_{n-k, 3}.
    \]
    Note that $A_n=f_{n,0}$. 
    Statements (1), (2) and (3) are the cases $m=1, 2, 3$, respectively.    
\end{proof}

\subsection{Strong noncrossing and enhanced set partitions}

We consider some variations of 2-colored set partitions enumerated by the sequences in Table~\ref{tab:quadrant}. Define a \emph{$2$-colored strong noncrossing set partition} to be a $2$-colored noncrossing set partition containing no two arcs $(a,b)$, $(b,c)$ of the same color.
\begin{theorem} \label{thm:strong-nc}
\label{thm:P_n}
The number of $2$-colored strong noncrossing set partitions of $[n]$ is $P_n$.
\end{theorem}
\begin{proof}
     
    Given a $2$-colored strong noncrossing set partition of $[n]$, read the vertices left to right, $1$ through $n$. Each vertex independently either closes an arc of color $i$ or closes none, and either opens an arc of color $j$ or opens none, where $i, j \in \{1, 2\}$.   By definition, a vertex cannot open and close arcs of the same color. Here we construct an $\mathbb{N}^2$-lattice walk of length $n$ from the origin to the origin. Each combination of arcs at a vertex $v$ corresponds to a move of the point $(x,y)$ in an $\mathbb{N}^2$-lattice walk, as follows:
    \[
        (x, y) \text{ moves in direction }
        \begin{cases}          
            E & \text{ if } v \text{ closes no arc,}\ v \text{ opens color } 1\\
            N  & \text{ if } v \text{ closes no arc,}\ v \text{ opens color } 2\\
            W  & \text{ if } v \text{ closes color } 1,\ v \text{ opens no arc }\\
            S  & \text{ if } v \text{ closes color } 2,\ v \text{ opens no arc }\\
            NW & \text{ if } v \text{ closes color } 1,\ v \text{ opens color } 2\\
            SE & \text{ if } v \text{ closes color } 2,\ v \text{ opens color } 1\\
            zero  & \text{ if } v \text{ closes no arc},\ v \text{ opens no arc}.\\
        \end{cases}
    \]
    Since an arc of color $i$ can be closed at $v$ only if 
    it opens at a vertex $u < v$, 
    the walk stays in $\mathbb{N}^2$. Moreover, it begins and ends at the origin, since every open arc is eventually closed. Thus, this is the lattice walk of length $n$ in the quarter plane $\mathbb{N}^2$ that start and end at $(0,0)$, taking steps in the six directions $N, S, E, W, NW, SE$ plus $1$ zero step; such walks are  enumerated by $P_n$. 
    \end{proof}
    \begin{remark}
        We point out the difference between the proofs of 
        Theorem~\ref{thm:r-nc-walk}/Corollary~\ref{cor:nc-walk} and Theorem~\ref{thm:strong-nc}. 
         Theorem~\ref{thm:r-nc-walk} and 
         Corollary~\ref{cor:nc-walk} give a bijection between $2$-colored noncrossing set partitions of $[n+1]$ and $9$-step lattice walks of \textbf{length $\mathbf{n}$}. The proofs there build its walk by reading, at each step, the arc opening at $v-1$ together with the arc closing at $v$. One could instead read both arcs at the same vertex $v$ and get  lattice walks of length $n+1$, as we do here for the strong-noncrossing case. However, for 
         $2$-colored noncrossing set partitions of $[n+1]$ this fails to be a bijection to all 9-step walks from $(0,0)$ to $(0,0)$ in $\mathbb{N}^2$ of length $n+1$: the arc closing at $v$ and the arc opening at $v$ may have the same color, and the resulting step is a zero step, which cannot happen when the walk is at the $x$- or $y$-axis. 
        The strong-noncrossing condition forbids exactly this situation, so in the proof of Theorem \ref{thm:strong-nc} every of the 7 steps 
        $\{E, N, W, S, NW, SE, zero\}$ is legal at any point in the quarter plane,  which leads to the desired  bijection from 2-colored strong noncrossing set partitions of $[n]$ to 7-step lattice walks in $\mathbb{N}^2$  of length $n$.  
        
    \end{remark}

      \begin{corollary}\label{cor:strong} 
The number of $2$-colored strong noncrossing set partitions of $[n]$ with no
singleton is $Q_n$.
\end{corollary}
    \begin{proof} 
    Under the bijection constructed in the proof of \Cref{thm:strong-nc}, 
each singleton in a 2-colored strong noncrossing set partition corresponds to a zero-step. Thus, 
removing all singletons  yields  
lattice paths in $\mathbb{N}^2$  with  steps in $\{E, N, W, S, NW, SE\}$, which are enumerated by $Q_n$.  
    
\end{proof} 
    

\Cref{thm:P_n} should be compared with that of 2-colored enhanced noncrossing set partitions of $[n]$, a notion defined in~\cite{CDDSY, Marberg2013}.

Let $P$ be a set partition of $[n]$. The set of \emph{enhanced arcs}
of $P$ is
\[
  \overline{\mathrm{Arc}}(P) = \mathrm{Arc}(P) \cup \{(i,i) : i \in \min(P) \cap \max(P)\},
\]
so that a loop is attached at each isolated point of $P$. An \emph{$r$-colored
enhanced set partition} of $[n]$ is a pair $\Lambda = (P, \phi)$ consisting of a
partition $P$ of $[n]$ together with a map
$\phi : \overline{\mathrm{Arc}}(P) \to [r]$. Its standard representation is the
usual arc diagram of $P$, drawn with a loop at every isolated point and with each
arc labeled by its color. We say that $\Lambda$ has an \emph{enhanced
$k$-crossing} if there are $k$ enhanced arcs $(i_1,j_1), \dots, (i_k,j_k) \in
\overline{\mathrm{Arc}}(P)$, all of the same color, with
\[
  i_1 < i_2 < \cdots < i_k \le j_1 < j_2 < \cdots < j_k.
\]
Let $\overline{\mathrm{cr}}(\Lambda)$ denote the largest $k$ for which $\Lambda$ has an enhanced
$k$-crossing. We say $\Lambda$ is \emph{enhanced $k$-noncrossing} if $\overline{\mathrm{cr}}(\Lambda) < k$. A $2$-colored enhanced noncrossing set partition is a $2$-colored enhanced set partition that is enhanced $2$-noncrossing. 

In Proposition 5.8 of \cite{Marberg2013} 
Marberg established a binomial transform relationship between $r$-colored set partitions and $r$-colored enhanced set partitions with bounded crossing and nesting numbers. Restricting this relationship to $r=2$  and summing over all possible nesting numbers yields  \Cref{thm:enhanced_x_n}, which is also proved by Burrill et.al \cite{Burrill-2016} via a bijection between hesitating walks in $\mathbb{N}^2$ and the non-intersecting triple representation of the Baxter numbers.  

\begin{theorem}
\label{thm:enhanced_x_n}
The number $B^s_n$ counts $2$-colored enhanced noncrossing set partitions of $[n]$.
\end{theorem}

We can derive this result from \Cref{thm:strong-nc}, as  $2$-colored enhanced noncrossing set partitions can be obtained from $2$-colored strong noncrossing set partitions by  assuming each existing isolated point has a loop of color 1, and adding some new isolated points with loops of  color 2. Hence 
the number of $2$-colored enhanced noncrossing set partitions of $[n]$ is the binomial transform of $P_n$, which is exactly $B_n^s$. 

Finally, we note that 2-colored enhanced noncrossing set partitions without singletons is the same as 2-colored strong noncrossing set partitions without singletons, which are counted by $Q_n$ via Corollary \ref{cor:strong}. 

\subsection{Lattice walks in quadrant plane and  semistandard Young tableaux} 

Lattice walk in $\mathbb{N}^2$  with 6-steps $\{N, S, W, E, NW, SE\}$ can be interpreted in terms of semistandard Young tableaux with 3 columns. 
Given a walk of length $n$ in $\mathbb{N}^2$ with steps in $\{N, S, W, E, NW, SE\}$, for each step of direction $X$, write $|X|$ for the number of $X$ steps in the walk. Then, at any position along the walk, it must satisfy the following inequalities, since the walk stays in $\mathbb{N}^2$:
\begin{align*} 
    |N| + |NW| &\geq |S| + |SE|\\
    |E| + |SE| &\geq |W| + |NW|.
\end{align*}
Adding $|E|$ to both sides of the first inequality and $|S|$ to both sides of the second, we may combine them into the single chain:
\begin{align}
\label{eq:steps} 
    |E| + |N| + |NW| \geq |E| + |S| + |SE| \geq |S| + |W| + |NW|.
\end{align}
Starting from the empty tableau $T_0=\emptyset$, read the walk one step at a time: if the $t$-th step has direction $X$, add a box labeled $t$ to each of the columns listed below.

\begin{center}
\begin{tabular}{c|c}
\hline
step $X$ & columns \\
\hline
$E$  & $1,\,2$ \\
$S$  & $2,\,3$ \\
$NW$ & $1,\,3$ \\
$N$  & $1$ \\
$SE$ & $2$ \\
$W$  & $3$ \\
\hline
\end{tabular}
\end{center}
We obtain a sequence of tableaux $T_0=\emptyset \subseteq T_1 \subseteq T_2 \subseteq \cdots \subseteq T_{n}$, 
where $T_t$ is the collection of boxes with entries at most $t$. By definition, 
each $T_t$ has at most three columns. 
The inequality~\eqref{eq:steps} guarantees that the shape of each $T_t$ is a Young diagram. 
Actually $T_t$'s are SSYTs since 
no two identical numbers are added in the boxes of the same column. 

Note that $T_n$ obtained from a walk always has rectangular shape $3 \times k$ with some $1 \leq k < n$: since the walk ends at $(0,0)$,  all three columns have the same length. 
Therefore, the $n$-th term of the sequence $Q_n$ is the number of rectangular semistandard Young tableaux with three columns whose weight, $\alpha$, is a composition 
$\alpha_1+ \alpha_2 + \cdots +\alpha_n$ such that $\alpha_i \in \{1, 2\}$ for $1\leq i \leq n$. 
By adding 0 steps, this interpretation expands to SSYT description for other three sequeneces, as given in \cite[Proposition 4.2]{Bostan-TWZ22}.

\subsection{Baxter tableaux and a cubical interpretation of $A_n$} \

Dulucq and Guibert \cite{DulucqGuibert1996} showed that $B_{n+1}=B_n^s$ counts Baxter tableaux, which are standard Young tableaux of shape $(n+1, n+1, n+1)$ with no consecutive entries in the same row. We will show these tableaux also give a geometric interpretation of $A_n$.
Let $G_n$ be the subgraph of the usual dual equivalence graph \cite{Haiman1992,Assaf2015} induced by these tableaux. We first show that every connected component of $G_n$ is a cube graph. Filling in these cubes produces a cubical complex $\mathcal X_n$, whose faces we then enumerate.

For a standard Young tableau $T$ with $N$ boxes,  
read the rows from bottom to top, and from left to right within each row. For $1<i<N$, the elementary dual-equivalence involution $d_i$ fixes $T$ if $i$ lies between $i-1$ and $i+1$ in this reading order. Otherwise, it exchanges $i$ with whichever of $i-1,i+1$ lies farther away. These are Haiman's elementary dual-equivalence moves \cite{Haiman1992}; see also \cite[Definition~2.2]{Assaf2015}. Thus two distinct Baxter tableaux are adjacent in $G_n$ precisely when one is obtained from the other by such a move.

\begin{lemma}
Let $T$ be a vertex of $G_n$ with middle-row entries
$b_1<\cdots<b_{n+1}$, and set
\[
J(T)=\{j\in[n]:b_{j+1}=b_j+3\}.
\]
Then the connected component containing $T$ is isomorphic to the
$|J(T)|$-dimensional cube graph. In particular, $T$ is isolated when $J(T)=\varnothing$.
\end{lemma}

\begin{proof}
We first characterize the edges that preserve the Baxter condition.
Suppose $T'=d_i(T)\neq T$ and both $T,T'$ are Baxter tableaux.
Since consecutive labels in $T$ lie in different rows, the labels
$i-1,i,i+1$ either occupy three distinct rows or have $i-1,i+1$
in the same row. In the latter case, either nontrivial exchange
creates consecutive labels in that row. Hence the three labels
must occupy distinct rows.

Since the move is nontrivial, $i$ lies in an outer row, and the
dual-equivalence rule exchanges the entries in the top and bottom
rows. Write the exchanged labels as $p,p+1$.
The entries $1$ and $3(n+1)$ occupy fixed corner cells, so neither
can be exchanged. Thus $p-1,p+2$ both exist.
Each must avoid both outer rows in order to satisfy the Baxter
condition before and after the exchange. Therefore $p-1,p+2$
are successive middle-row entries, and every edge exchanges
$(b_j+1,b_j+2)$ for some $j\in J(T)$.

Conversely, suppose $b_j=a$ and $b_{j+1}=a+3$.
The entries $a+1,a+2$ lie in the outer rows, and the Baxter
condition forces them into different rows.
Let $(r,s,t)$ be the row lengths of the subtableau containing
the entries $[a]$.
Since $a$ lies in the middle row, we have
$r\geq s$ and $s-1\geq t$.
Consequently, the next top cell $(1,r+1)$ and bottom cell
$(3,t+1)$ can be added in either order.
After both additions the shape is $(r+1,s,t+1)$, and adding
the middle cell containing $a+3$ gives $(r+1,s+1,t+1)$
in both cases. Hence all later entries can remain unchanged,
and exchanging $a+1,a+2$ preserves standardness.

The exchange also preserves the Baxter condition: $a+1,a+2$
remain in different outer rows, while their neighboring labels
$a,a+3$ remain in the middle row.
Reading the triple $a,a+1,a+2$ shows that this exchange is
$d_{a+1}$. This proves the edge characterization.

Every retained exchange leaves the middle row unchanged, so
$J(T)$ remains unchanged throughout the component.
If $j<\ell$ belong to $J(T)$, then
\[
b_\ell\geq b_{j+1}=b_j+3,
\]
so the corresponding label pairs are disjoint.
Thus these exchanges commute.

For $\epsilon\in\{0,1\}^{J(T)}$, let $T_\epsilon$ be obtained
from $T$ by exchanging $b_j+1,b_j+2$ precisely when
$\epsilon_j=1$.
All these tableaux are valid, and different binary vectors give
distinct tableaux because the exchanged pairs are disjoint.
Every tableau in the component has this form, since the exchanges
above exhaust its edges.
Moreover, $T_\epsilon$ and $T_{\epsilon'}$ are adjacent precisely
when $\epsilon,\epsilon'$ differ in one coordinate.
Hence $\epsilon\mapsto T_\epsilon$ is a graph isomorphism
from the \(|J(T)|\)-dimensional cube graph onto the component containing $T$.
\end{proof}
For $n=2$, the six Baxter tableaux form one square and two isolated vertices. The square has independent directions $(3,4)$ and $(6,7)$. To illustrate contraction, consider its edge
\[
\begin{ytableau}
1 & 3 & 6 \\
2 & 5 & 8 \\
4 & 7 & 9
\end{ytableau}
\quad
\xleftrightarrow{\ (6\,7)\ }
\quad
\begin{ytableau}
1 & 3 & 7 \\
2 & 5 & 8 \\
4 & 6 & 9
\end{ytableau}.
\]
Deleting $6,7,8$ from either endpoint, closing the gaps within each row,
and standardizing gives the same smaller Baxter tableau
\[
\begin{ytableau}
1&3\\
2&5\\
4&6
\end{ytableau}
\]
We record $j=2$, since the contracted direction lies between the
second and third middle-row entries. This position and the smaller
tableau recover the original edge: increase the final entry $6$ to
$9$, insert $6,7$ in the outer rows in either assignment, and insert
$8$ after the second middle-row entry $5$.
The following proposition extends this operation to faces of every dimension.

\begin{proposition}
For each connected component of $G_n$ isomorphic to a
$d$-dimensional cube graph, take a $d$-dimensional cube
together with all its faces. Let $\mathcal X_n$ be the
disjoint union of these cubes, where isolated vertices
are regarded as zero-dimensional cubes.
Then, for $0\leq k\leq n$, the number $f_k(\mathcal X_n)$
of $k$-dimensional faces is
\[
f_k(\mathcal X_n)=\binom{n}{k}B_{n-k+1}.
\]
\end{proposition}

\begin{proof}
Let $f_{n,k}=f_k(\mathcal X_n)$.
Since the vertices are precisely the Baxter tableaux,
$f_{n,0}=B_{n+1}=B_n^s$.
For $1\leq k\leq n$, we first prove
\[
k f_{n,k}=n f_{n-1,k-1}
\]
by counting $k$-faces with one distinguished free direction.

All vertices of a face have the same middle row.
Suppose the distinguished direction exchanges $a+1,a+2$ between
the $j$-th and $(j+1)$-th middle-row entries $a,a+3$.
In every vertex, delete $a+1,a+2,a+3$, close the gaps within each
row, and decrease every remaining label greater than $a+3$ by $3$.
Each row loses one cell, and every surviving prefix after the
deleted block has all three row lengths reduced by one.
Thus standardness is preserved.
The Baxter condition is also preserved, since the surviving entries at the join lie in the middle row and an outer row.
The distinguished direction is collapsed, while the other free
directions remain free, giving a $(k-1)$-face of $\mathcal X_{n-1}$.
Record $j\in[n]$.

Conversely, take a $(k-1)$-face of $\mathcal X_{n-1}$ and choose
$j\in[n]$. Let $a$ be its common $j$-th entry in the middle row.
In every vertex, increase all labels greater than $a$ by $3$.
Insert $a+1,a+2$ in the two outer rows in either assignment,
and insert $a+3$ immediately after $a$ in the middle row,
shifting larger entries to the right.
The corner argument in the preceding lemma guarantees validity.
Retain the existing free directions and distinguish the newly
inserted direction.
This constructs a unique $k$-face with a distinguished direction
and reverses contraction.

There are $k$ choices of distinguished direction on the first side
and $n$ choices of insertion position on the second.
The recurrence therefore holds, and iteration gives
\[
f_{n,k}
=\frac{n(n-1)\cdots(n-k+1)}{k!}\,f_{n-k,0}
=\binom{n}{k}B_{n-k+1}.
\]
\end{proof}

Combining this proposition with the Baxter binomial identity gives
\[
\#\{\text{nonempty faces of }\mathcal X_n\}
=\sum_{k=0}^{n}\binom{n}{k}B_{n-k+1}
=A_n.
\]
It would be interesting to find a direct bijection between these
faces and the $2$-colored noncrossing set partitions counted by $A_n$.

\subsection{Other combinatorial interpretations of $A_n$ } \ 

We conclude with  three additional combinatorial interpretations of the sequence $A_n$. 

\begin{enumerate} 
\item \textbf{Certain Kostka numbers  and non-elliptic $sl_3$-webs.} \   
The Kostka number $K_{\lambda, \mu}$  appear naturally in symmetric function theory and counting problems related to tableaux. 
They are indexed by an integer partition $\lambda$ and a composition $\mu$ such that $\sum_i \mu_i=|\lambda|$. The number $K_{\lambda, \mu}$ counts  semistandard Young tableaux  of shape $\lambda$ that filled with $\mu_i$ copies of the number $i$. 

In \cite[Corollary 2.3]{KrishnanNeville2020} Krishnan and Neville provided a bijective proof that the Kostka number $K_{\square_{w \times (n+1)}, \mu_{w-1}^{n+1, 1}}$ is equal to  $L_n(w)$,  the number of permutations of length $n+w$ containing $12\cdots w$ as an LIS.  
Here the weight $\mu_{w-1}^{n+1, 1}=((w-1)^n, 1^{w+n})$ and the shape $\square_{w \times (n+1)}$ is the rectangle diagram with width $w$ and height $n+1$. 
Specializing to $w=3$, it means that $L_n(3)$ equals the number of semistandard Young tableaux  of shape $3 \times (n+1)$ (of $3$ columns) 
and weight $(2^n, 1^{n+3})$; equivalently, these tableaux are 
filled with $\{1^2, \cdots, n^2, n+1, \dots, 2n+3\}. $  This gives another interpretation of the sequence $A_n$. 

The sequence $A_n$ also connected to the representation theory of the quantum group $U_q(sl_3)$. 
The $sl_3$ spider, introduced by Kuperberg \cite{Kuperberg},  is a diagrammatic, braided monoidal category encoding the representation of $U_q(sl_3)$, 
with morphisms represented by certain planar trivalent graphs
called \emph{webs}. 
A web is called \emph{non-elliptic}, or \emph{reduced},  if it has no internal circle, bigon, or square. Non-elliptic webs form a basis of the corresponding invariant space. It is proved (see, for example, \cite[Proposition 1]{Russell13}) that 
the number  $K_{\square_{3 \times (n+1)}, \mu_{2}^{n+1, 1}}$  is equal to 
the number of non-elliptic webs in Hom($s, \emptyset$), where $s$ is a sign string of length $3(n+1)$ with $n$ minuses and 
$2n+3$ pluses.  Thus, $A_n$  simultaneously enumerates a family of permutations, semistandard Young tableaux, and non-elliptic 
$sl_3$-webs.

\item In \cite{BHPYZ25} Berikkyzy et al.~studied the correspondence between integer sequences and vacillating tableaux through the bijection
$DI_n^k$, introduced  by Halverson and Lewandowski \cite{HL05} to prove a combinatorial identity arising  from the representation theory of partition algebras. Within this framework,  
$A_n$ counts the integer sequences in  $[n+3]^n$ with the full VT-index, that is, under the DI-map $DI_{n+3}^n$,  the resulting shape 
satisfies  $\lambda_1=3$. 

\item 
While working on \cite{BHPYZ25}, the last three authors of the present paper also noticed 
that $A_n$ is the number of  words on the multi-set $\{1, 2, 3, 1, 2, 3,  \dots, n\} $ that have $123$ as a longest strictly-increasing subsequence. 
To see this, apply dual RSK row insertion to these words, whereby each entry $x$ bumps the leftmost entry greater than or equal to $x$.

\end{enumerate}

\medskip 

\noindent 
\section*{Declarations}

\noindent 
\textbf{Acknowledgements.}

We thank ICERM for hosting the 2021 “Research Community in Algebraic Combinatorics” program and for supporting collaborations for the last three authors during the summers of 2023 and 2024. This problem arose from those collaborations.

Yan was partially supported by the Simons Collaboration Grant for Mathematics 704276. \\

\noindent  
\textbf{AI Declaration.}  

All the results in this paper are obtained by the authors. There is no use of any AI tools in the research process.  

During the preparation of this work, the authors used  ChatGPT-4o and 6 Pro for Latex codes for certain mathematical formulas and grammar checking.    After using this tool/service, the authors reviewed and edited the content as needed and take full responsibility for the content of the published article.

\bibliographystyle{plain}
\bibliography{reference}

@article {BHPYZ24a,
    AUTHOR = {Berikkyzy, Zhanar and Harris, Pamela E. and Pun, Anna and Yan,
              Catherine and Zhao, Chenchen},
     TITLE = {On the limiting vacillating tableaux for integer sequences},
   JOURNAL = {J. Comb.},
  FJOURNAL = {Journal of Combinatorics},
    VOLUME = {15},
      YEAR = {2024},
    NUMBER = {3},
     PAGES = {383--400},
      ISSN = {2156-3527,2150-959X},
   MRCLASS = {05A18 (05A15 05E10)},
  MRNUMBER = {4835096},
MRREVIEWER = {Annamalai\ Tamilselvi},
       DOI = {10.4310/joc.240907013731},
       URL = {https://doi.org/10.4310/joc.240907013731},
}

@article {BHPYZ24b,
    AUTHOR = {Berikkyzy, Zhanar and Harris, Pamela E. and Pun, Anna and Yan,
              Catherine and Zhao, Chenchen},
     TITLE = {Combinatorial identities for vacillating tableaux},
   JOURNAL = {Integers},
  FJOURNAL = {Integers. Electronic Journal of Combinatorial Number Theory},
    VOLUME = {24A},
      YEAR = {2024},
     PAGES = {Paper No. A4, 36},
      ISSN = {1553-1732},
   MRCLASS = {05A17 (05A15 05A18 05E10)},
  MRNUMBER = {4750796},
MRREVIEWER = {Joseph\ Kung},
       DOI = {10.5281/zenodo.11352611},
       URL = {https://doi.org/10.5281/zenodo.11352611},
}

@article {BHPYZ25,
    AUTHOR = {Berikkyzy, Zhanar and Harris, Pamela E. and Pun, Anna and Yan,
              Catherine and Zhao, Chenchen},
     TITLE = {On the correspondence between integer sequences and
              vacillating tableaux},
   JOURNAL = {Enumer. Comb. Appl.},
  FJOURNAL = {Enumerative Combinatorics and Applications},
    VOLUME = {5},
      YEAR = {2025},
    NUMBER = {1},
     PAGES = {Paper No. S2R7, 15},
      ISSN = {2710-2335},
   MRCLASS = {05E10 (05A05)},
  MRNUMBER = {4826955},
MRREVIEWER = {Matt\ S.\ Davis},
       DOI = {10.54550/eca2025v5s1r7},
       URL = {https://doi.org/10.54550/eca2025v5s1r7},
}

@article{bouvel2012,
    author={Bouvel, Mathilde and Guibert, Olivier},
    title={Enumeration of permutations sorted with two passes through a stack and  $D_8$-symmetries},
    journal={Discrete Mathematics and Theoretical Computer Science,  DMTCS Proceedings, DMTCS Proceedings vol. AR, 24th International Conference on Formal Power Series and Algebraic Combinatorics (FPSAC 2012)},
    volume={},
    number={},
    pages={757--768},
    year={2012},
    publisher={}
}

@article{Bostan-TWZ22,
    author = {Bostan, Alin and Tirrell, Jordan and Westbury, Bruce W. and Zhang, Yi},
    title = {On some combinatorial sequences associated to invariant theory},
    journal = {European J. Combin.},
    fjournal = {European Journal of Combinatorics},
    volume = {105},
    year = {2022},
    pages = {Paper No. 103554, 22},
    issn = {0195-6698,1095-9971},
    mrclass = {05A15 (05A18 11B83)},
    mrnumber = {4426083},
    doi = {10.1016/j.ejc.2022.103554},
    url = {https://doi.org/10.1016/j.ejc.2022.103554},
}

@article {Burrill-2016,
    AUTHOR = {Burrill, Sophie and Courtiel, Julien and Fusy, Eric and
              Melczer, Stephen and Mishna, Marni},
     TITLE = {Tableau sequences, open diagrams, and {B}axter families},
   JOURNAL = {European J. Combin.},
  FJOURNAL = {European Journal of Combinatorics},
    VOLUME = {58},
      YEAR = {2016},
     PAGES = {144--165},
      ISSN = {0195-6698,1095-9971},
   MRCLASS = {05A19 (05A15 05A18 05E10)},
  MRNUMBER = {3530626},
MRREVIEWER = {Sam\ Hopkins},
       DOI = {10.1016/j.ejc.2016.05.011},
       URL = {https://doi.org/10.1016/j.ejc.2016.05.011},
}

@article {CDDSY,
    AUTHOR = {Chen, William Y. C. and Deng, Eva Y. P. and Du, Rosena R. X.
              and Stanley, Richard P. and Yan, Catherine H.},
     TITLE = {Crossings and nestings of matchings and partitions},
   JOURNAL = {Trans. Amer. Math. Soc.},
  FJOURNAL = {Transactions of the American Mathematical Society},
    VOLUME = {359},
      YEAR = {2007},
    NUMBER = {4},
     PAGES = {1555--1575},
      ISSN = {0002-9947,1088-6850},
   MRCLASS = {05A18 (05A15 05E10)},
  MRNUMBER = {2272140},
MRREVIEWER = {Timothy\ Y.\ Chow},
       DOI = {10.1090/S0002-9947-06-04210-3},
       URL = {https://doi.org/10.1090/S0002-9947-06-04210-3},
}

@article{DulucqGuibert88,
    author = {S. Dulucq, O. Guibert},
    title ={Baxter permutations} ,
    journal = {Disc. Math.},
    year = {1988}, 
    volume={180}, 
    pages={143--156}, 
    
}

@article{Aval2023BaxterTLT,
    author  = {Jean-Christophe Aval and
             Adrien Boussicault and
             Mathilde Bouvel and
             Olivier Guibert and
             Matteo Silimbani},
    title   = {Baxter tree-like tableaux},
    journal = {Australasian Journal of Combinatorics},
    volume  = {86},
    number  = {1},
    pages   = {24--75},
    year    = {2023},
    issn    = {2202-3518}
}

@article{Giraudo2012,
    author    = {Samuele Giraudo},
    title     = {Algebraic and combinatorial structures on pairs of twin binary trees},
    journal   = {Journal of Algebra},
    volume    = {360},
    pages     = {115--157},
    year      = {2012},
    issn      = {0021-8693},
    doi       = {10.1016/j.jalgebra.2012.03.025}
}

@article {HL05,
    AUTHOR = {Halverson, Tom and Lewandowski, Tim},
     TITLE = {R{SK} insertion for set partitions and diagram algebras},
   JOURNAL = {Electron. J. Combin.},
  FJOURNAL = {Electronic Journal of Combinatorics},
    VOLUME = {11},
      YEAR = {2004/06},
    NUMBER = {2},
     PAGES = {Research Paper 24, 24},
      ISSN = {1077-8926},
   MRCLASS = {05E10 (05A18 20C30)},
  MRNUMBER = {2195430},
MRREVIEWER = {Andrew\ Mathas},
       DOI = {10.37236/1881},
       URL = {https://doi.org/10.37236/1881},
}

@article{Marberg2013,
    author  = {Marberg, Eric},
    title   = {Crossings and Nestings in Colored Set Partitions},
    journal = {The Electronic Journal of Combinatorics},
    volume  = {20},
    number  = {4},
    pages   = {Paper P6},
    year    = {2013},
    doi     = {10.37236/3163},
    eprint  = {1203.5738},
}

@article{Baxter1964,
    author  = {Baxter, Glen},
    title   = {On Fixed Points of the Composite of Commuting Functions},
    journal = {Proceedings of the American Mathematical Society},
    volume  = {15},
    number  = {6},
    pages   = {851--855},
    year    = {1964},
    doi     = {10.2307/2034894}
}

@article{BabsonSteingrimsson2000,
    author  = {Babson, Eric and Steingr{\'i}msson, Einar},
    title   = {Generalized Permutation Patterns and a Classification of the Mahonian Statistics},
    journal = {S{\'e}minaire Lotharingien de Combinatoire},
    volume  = {44},
    pages   = {Art.\ B44b, 18 pp.},
    year    = {2000}
}

@article{FelsnerFusyNoyOrden2011,
    author  = {Felsner, Stefan and Fusy, {\'E}ric and Noy, Marc and Orden, David},
    title   = {Bijections for {B}axter Families and Related Objects},
    journal = {Journal of Combinatorial Theory, Series A},
    volume  = {118},
    number  = {3},
    pages   = {993--1020},
    year    = {2011},
    doi     = {10.1016/j.jcta.2010.03.017}
}

@article{ChungGrahamHoggattKleiman1978,
    author  = {Chung, Fan R. K. and Graham, Ronald L. and Hoggatt, Jr., Verner E. and Kleiman, Mark},
    title   = {The Number of {B}axter Permutations},
    journal = {Journal of Combinatorial Theory, Series A},
    volume  = {24},
    number  = {3},
    pages   = {382--394},
    year    = {1978},
    doi     = {10.1016/0097-3165(78)90068-7}
}

@article{Rea05,
    author = {N. Reading},
    title = {Lattice congruences, fans and Hopf algebras}, 
    journal ={J. Combin. Theory Ser. A},
    volume = {110}, 
     number ={2}, 
     year  = {2005}, 
     pages = {237–273}, 
}

@article{Russell13, 
    author = {Russell, H.M.},
    title = {bijection between semistandard tableaux and non-elliptic $sl_3$ webs},
    journal ={J. Algebr. Comb.},
    volume ={38}, 
    pages={851--862}, 
    year = {2013}, 
    doi ={https://doi.org/10.1007/s10801-013-0428-y}
}

@article{KrishnanNeville2020,
    author  = {Krishnan, Arjun and Neville, Scott},
    title   = {Kostka Numbers and Longest Increasing Subsequences},
    journal = {arXiv preprint arXiv:1907.03881},
    year    = {2020},
    eprint  = {1907.03881},
    archivePrefix = {arXiv},
    primaryClass  = {math.CO},
    doi     = {10.48550/arXiv.1907.03881},
    note    = {v2, 21 July 2020},
}

@article{BousquetMelou2003,
    author  = {Bousquet-M{\'e}lou, Mireille},
    title   = {Four classes of pattern-avoiding permutations under one roof:
             generating trees with two labels},
    journal = {The Electronic Journal of Combinatorics},
    volume  = {9},
    number  = {2},
    pages   = {R19},
    year    = {2003},
    doi     = {10.37236/1685},
    url     = {https://www.combinatorics.org/ojs/index.php/eljc/article/view/v9i2r19},
}

@misc{OEIS,
  author = {{OEIS Foundation Inc.}},
  title  = {The {O}n-{L}ine {E}ncyclopedia of {I}nteger {S}equences},
  year   = {2026},
  note   = {Published electronically at
            \url{https://oeis.org}}
}

@book{Viennot81,
    author = {G. Viennot},
    title = {A bijective proof for the number of Baxter permutations },
    journal = {Seminaire Lotharingien de Combinatoire},
    year = {1981}, 
    publisher={Le Klebach}, 
}

@article{West95,
    author ={J West},
    title = {Generating trees and the Catalan and Schr\"oder numbers},  
   journal={Disc. Math.}, 
    volume={146}, 
    year = {1995}, 
   pages={247--262}, 
}

@article{DulucqGuibert1996,
  author  = {Dulucq, Serge and Guibert, Olivier},
  title   = {Stack words, standard tableaux and {Baxter} permutations},
  journal = {Discrete Mathematics},
  volume  = {157},
  year    = {1996},
  pages   = {91--106},
  doi     = {10.1016/S0012-365X(96)83009-3}
}

@article{Assaf2015,
  author  = {Assaf, Sami H.},
  title   = {Dual equivalence graphs {I}: A new paradigm for {Schur} positivity},
  journal = {Forum of Mathematics, Sigma},
  volume  = {3},
  year    = {2015},
  pages   = {e12},
  doi     = {10.1017/fms.2015.15}
}

@article{Haiman1992,
  author  = {Haiman, Mark D.},
  title   = {Dual equivalence with applications, including a conjecture of {Proctor}},
  journal = {Discrete Mathematics},
  volume  = {99},
  number  = {1--3},
  pages   = {79--113},
  year    = {1992},
  doi     = {10.1016/0012-365X(92)90368-P}
}

@article{Kuperberg,
    author ={Kuperberg, G} ,
    title = {Spiders for rank 2 Lie Algebras},
    journal ={Commun. Math. Phys.},
    volume ={180}, 
 number ={1}, 
    year = {1996},
    pages={109--151},
}

\appendix

\section{Maple verification}\label{app:maple-verification}

The following Maple code verifies the summation in \eqref{eq:combined-recurrence-sum}. The variable \texttt{n} in the code corresponds to $N$ in the proof. The first command computes the expanded polynomial $E(N,k)$, and \texttt{expr} is the summand in \eqref{eq:combined-recurrence-sum}. The final command returned $0$ in the original computation.

\begin{lstlisting}[style=maplecode]
with(combinat);
k := 'k';
n := 'n';
simplify(9*(n - k + 1)*(n - k + 2)^2*(n - k + 3)*(9*k^3 - 12*k^2*n + 4*k*n^2 - 39*k^2 + 34*k*n - 6*n^2 + 54*k - 24*n - 18) - 2*(5*n^2 - 4*n - 3)*(n - k + 2)*(n - k + 3)*(9*k^3 - 12*k^2*(n + 1) + 4*k*(n + 1)^2 - 39*k^2 + 34*k*(n + 1) - 6*(n + 1)^2 + 54*k - 24*(n + 1) - 18) + (n + 1)^2*(n - 2)*(n + 2)*(9*k^3 - 12*k^2*(n + 2) + 4*k*(n + 2)^2 - 39*k^2 + 34*k*(n + 2) - 6*(n + 2)^2 + 54*k - 24*(n + 2) - 18));

expr := (n - k + 4)*(n - k + 5)*binomial(n + 2, k)*binomial(n + 2, k - 3)*binomial(2*k - 2, k - 1)*(81*k^7 + (-432*n - 999)*k^6 + (864*n^2 + 4590*n + 5211)*k^5 + (-816*n^3 - 7488*n^2 - 20190*n - 14967)*k^4 + (368*n^4 + 5384*n^3 + 25816*n^2 + 47146*n + 25644)*k^3 + (-64*n^5 - 1664*n^4 - 13236*n^3 - 44200*n^2 - 61406*n - 26178)*k^2 + (160*n^5 + 2484*n^4 + 14332*n^3 + 37236*n^2 + 41740*n + 14568)*k - 96*n^5 - 1224*n^4 - 5712*n^3 - 12096*n^2 - 11256*n - 3312)/(2*k - 3);

sum(expr, k = 3 .. n + 2);
\end{lstlisting}
  
\end{document}